\documentclass[a4paper]{amsart}
\usepackage{amssymb,amsmath,float,amsfonts,latexsym,amsthm,comment,pinlabel,comment}
\usepackage{tikz}
\usetikzlibrary{arrows}
 \usepackage{tikz-cd}
\usetikzlibrary{matrix,arrows,decorations.pathmorphing}
\usetikzlibrary{decorations.markings}

\numberwithin{equation}{section}

\usepackage[mathscr]{eucal}

\usepackage[T1]{fontenc}
\usepackage{xcolor}
\definecolor{darkgreen}{RGB}{0,100,0}
\usepackage[dvipsnames]{xcolor}
\usepackage{txfonts}
\usepackage[pdftex,bookmarks=true]{hyperref}
\usepackage{amsthm}
\usepackage{graphicx}
\usepackage{import}
\usepackage{epsfig}
\usepackage{enumerate}
\usepackage[all]{xy}
\theoremstyle{plain}
\newtheorem{thm}[subsection]{Theorem}

\newtheorem{defn}[subsection]{Definition}

\newtheorem{lemma}[subsection]{Lemma}
\newtheorem{remark}[subsection]{Remark}
\newtheorem{cor}[subsection]{Corollary}

\theoremstyle{definition}

\newtheorem{assumption}[subsection]{Assumption}

\numberwithin{equation}{section}

\author{Aman Kumar}
\address{
School of Mathematics \& Computer Science\\
Indian Institute of Technology Goa\\
At Goa College of Engineering Campus\\
Farmagudi, Ponda-403401 \\
Goa, India}
\email{aman24232202@iitgoa.ac.in}

\author{Jitendra Nath Naik}
\address{
School of Mathematics \& Computer Science\\
Indian Institute of Technology Goa\\
At Goa College of Engineering Campus\\
Farmagudi, Ponda-403401 \\
Goa, India}
\email{jitendra20232201@iitgoa.ac.in}

\author{Lok Pati Tripathi$^*$}
\address{
School of Mathematics \& Computer Science\\
Indian Institute of Technology Goa\\
At Goa College of Engineering Campus\\
Farmagudi, Ponda-403401 \\
Goa, India}
\email{lokpati@iitgoa.ac.in}
\thanks{$^*$Corresponding author(lokpati@iitgoa.ac.in).}

\definecolor{revred}{RGB}{0,0,0}             
\definecolor{red}{RGB}{0,0,0}                
\newcommand{\rev}[1]{#1}                     
 \hypersetup{
    colorlinks=true,       
    linkcolor=blue,        
    citecolor=blue,        
    urlcolor=blue          
}
\begin{document}

\title[Semilinear SEEs driven by fBm with rough data: Well-posedness and blow-up alternative]{Semilinear Stochastic
Evolution Equations Driven by Fractional Brownian Motion \((H\in(0,1))\) with Rough Initial Data: Well-Posedness and Blow-Up
Alternative}

\maketitle
\section*{Abstract}

We study semilinear stochastic evolution equations driven by additive fractional Brownian motion with Hurst parameter $H \in (0,1)$, allowing rough initial data as well as drift and diffusion operators (possibly singular at $t=0$) to take values in negative-order fractional-power spaces. Within an analytic semigroup framework under locally Lipschitz drifts, we prove existence, uniqueness, and a blow-up alternative for maximal local mild solutions over the full range of $H$. Finally, we establish global well-posedness of the stochastic Allen--Cahn equation \rev{in dimensions $d\in\{1,2,3\}$} with nonsmooth initial data \rev{(in $L^2(\mathcal O)$ for $d=1$, and in $\dot V^\mu$ with $\mu>0$ for $d=2$ and $\mu>\frac12$ for $d=3$)}, covering spatially colored noise and\rev{, for $d\in\{1,2\}$,} fractional-in-time, white-in-space noise under explicit conditions on $H$ depending on the spatial dimension and noise regularity.

\vspace{0.5em}
\noindent\textbf{Keywords:} Stochastic partial differential equations; stochastic Allen--Cahn equation; fractional Brownian motion; Skorokhod integral; well-posedness; rough initial data.

\section{Introduction}
Stochastic evolution equations (SEEs) provide a rigorous mathematical framework for modeling spatio-temporal systems subject to random fluctuations across continuous media. In many complex physical, biological, and engineering applications, environmental noise exhibits memory effects, anomalous diffusion, or temporal self-similarity that cannot be captured by standard Wiener processes\rev{, see}~\cite{METZLER20001,MR3042495}. To account for these path-dependent phenomena, stochastic systems driven by fractional Brownian motion (fBm) $(B^H(t))_{t \ge 0}$ with Hurst parameter $H \in (0,1)$ have attracted substantial attention in recent years\rev{, see}~\cite{MR2387368,MR242239}. The non-Markovian nature and lack of the semimartingale property for   {$H \neq \frac{1}{2}$} introduce fundamental   {analytical} challenges, requiring specialized stochastic calculus techniques tailored to both the sub-diffusive (  {$H < \frac{1}{2}$}) and super-diffusive (  {$H > \frac{1}{2}$}) regimes.

In this paper, we consider the following semilinear   {stochastic evolution equation (SEE)} driven by additive fractional Brownian motion:
\begin{equation}
\begin{cases}
  {du(t)+Au(t)\,dt = F(t,u(t))\,dt + G(t)\,dB^H(t), \quad t\in(0,T],}\\
u(0) = u_0.
\end{cases}
\label{eq:SPDE}
\end{equation}
Here, $T>0$ is a fixed time horizon, and $\{u(t)\}_{t\in[0,T]}$ is a process that takes values in a real separable Hilbert space $V$, defined in a filtered probability space $(\Omega,\mathcal{F},\{\mathcal{F}_t\}_{t\ge 0},\mathbb{P})$ with normal filtration $\{\mathcal{F}_t\}_{t\ge 0}$. Moreover, $\{B^H(t)\}_{t\in[0,T]}$ denotes a $Q$-fractional Brownian motion ($Q$-fBm) with Hurst parameter $H\in(0,1)$, and $A:D(A)\subset V\to V$ is a densely defined, self-adjoint, positive definite linear operator (not necessarily bounded) with compact inverse.
  In recent decades, stochastic calculus with respect to fBm and the
associated theory of SEEs have advanced substantially, particularly in the
regime $H>\frac{1}{2}$\rev{, see}, for instance,
\cite{MR1622583,MR1978896,MR1822771,MR2378138}
and the references therein. In the infinite-dimensional setting,   {SEEs} driven by Hilbert-space-valued fBm have also been studied
by several authors\rev{, see}~\cite{MR2803093,MR1912142,MR2481295,MR1994773,MR3459731}.

In contrast, the well-posedness of SEEs in the rough regime
$H\in(0,\frac{1}{2})$ presents significant analytical challenges. Since fBm is
not a semimartingale when $H\neq\frac{1}{2}$, classical It\^{o} calculus is not
applicable, and for $H<\frac{1}{2}$ its sample paths are generally too irregular
for the Young integration theory used for state-dependent noise. Several works
have addressed these difficulties. For $H\in(\frac{1}{3},\frac{1}{2}]$ with additional regularity assumptions on
the globally Lipschitz drift coefficient, global well-posedness has been established~\cite{MR3479690,MR4665496}. Moreover, linear SEEs driven by additive fBm have been analyzed across the full range $H\in(0,1)$\rev{, see}~\cite{MR2013981}. More recently, Ding and Wang~\cite{MR4754726} established global well-posedness for \rev{SEEs driven by multiplicative} fBm over the same range $H\in(0,1)$, assuming globally Lipschitz nonlinearities and initial data $u_0\in L^p(\Omega; D(A^{\gamma/2}))$ with $p\ge 2$, $\beta\in(0,1]$, and $\gamma\in[0,\beta)$. 

Furthermore, only limited results are available in the literature concerning maximal local solutions and blow-up for SEEs driven by fBm with locally Lipschitz nonlinearities. Using generalized Young integration and rough path theory, Garrido-Atienza et al.~\cite{MR3423246} and Hesse and Neam\c{t}u~\cite{MR4001062} established the existence of pathwise local solutions to SEEs driven by multiplicative fBm for $H\in(1/3,1/2]$. Turning to finite-time blow-up, solutions to SEEs in the regime $H\ge 1/2$ were investigated by Dozzi et al.~\cite{MR3236070} and Dung~\cite{MR3915357} for nonnegative, nontrivial $C^2$ initial data. For $H>1/2$, Sankar et al.~\cite{sankar2022blow} extended this blow-up analysis to \rev{systems driven by a combination of Brownian and fractional Brownian motions, with} $C^2$ initial data on a bounded domain, while Dozzi et al.~\cite{MR4631988} examined the blow-up behavior of a semilinear SPDE driven by a mixture of multiplicative \rev{Brownian motion} and fBm with initial data in $L^\infty(\mathcal{O})$. For nonlocal equations, Sankar et al.~\cite{MR5131079} employed a \rev{random transformation of Doss--Sussmann type} to establish global existence, blow-up time bounds, and blow-up probability estimates for a nonlocal Dirichlet reaction--diffusion equation on a smooth bounded domain $D\subset\mathbb{R}^d$ ($d\ge 1$) driven by linear multiplicative scalar fBm with $H\in[1/2,1)$, assuming bounded, nonnegative, nontrivial $C^2$ initial data. Addressing the rougher regime $H>1/3$, L\'opez-Mimbela and P\'erez-Su\'arez~\cite{MR4844817} used pathwise rough integration to prove local well-posedness with a blow-up alternative (as well as finite-time blow-up for nonnegative superlinear drifts) for semilinear Dirichlet heat equations on bounded $C^2$ domains in $\mathbb{R}^d$ driven by linear multiplicative scalar fBm with continuous initial data vanishing on the boundary.

Taken together, these studies focus primarily on multiplicative (often scalar) fBm in the regime $H > 1/3$\rev{,} with most blow-up results restricted to $H \ge 1/2$\rev{, to} concrete differential operators and \rev{to} regular, typically nonnegative initial data. These restrictions stem largely from the multiplicative noise structure, as existing analyses typically rely on pathwise transformations or rough-path integration that face significant barriers when $H \le \tfrac{1}{3}$. \rev{In the additive setting the noise is state-independent, and these barriers do not arise: the difference of the solution and the stochastic convolution satisfies a random evolution equation without stochastic integral. Accordingly, some results are available for all $H\in(0,1)$. Duncan et al.~\cite{MR2481295} proved existence and uniqueness of weak and mild solutions for SEEs driven by cylindrical fBm, the latter for nonlinearities of polynomial growth satisfying a one-sided dissipativity condition, and Bl\"omker and Neam\c{t}u~\cite{BlomkerNeamtu2022} studied maximal mild solutions of SPDEs with cubic nonlinearities and trace-class fBm near a change of stability. In these works, however, the diffusion operator is constant in time, and the initial data belong to the space on which the nonlinearity is defined.} \rev{To} the best of our knowledge, \rev{a theory of maximal local mild solutions with a blow-up alternative for the abstract SEE~\eqref{eq:SPDE}, with general locally Lipschitz drifts, rough initial data and time-dependent, possibly singular diffusion operators, has not yet been} established, \rev{in particular} for $H \le \tfrac{1}{3}$.

Bridging this gap, Theorem~\ref{thm:Local existence} establishes existence, uniqueness, and a blow-up alternative for maximal local mild solutions across all $H \in (0,1)$ with locally Lipschitz drift $F$ and rough initial data $u_0 \in L^0(\Omega,\mathcal{F}_0;D(A^{\mu/2}))$, where \rev{$\mu\in\mathbb R$ (possibly negative)} satisfies Assumption~\ref{asmp:parameter} \rev{(for $H<\frac12$ the diffusion operator is also required to satisfy the temporal regularity condition~\eqref{eq:asmp_diffusion_holder})}. The key idea is to decouple the initial data regularity $\mu$ from the regularity index $\nu$ of the space $D(A^{\nu/2})$ on which $F$ acts, allowing local Lipschitz conditions to be formulated in a time-weighted norm $\|\cdot\|_{\lambda,t}$ (Subsection~\ref{subsec:maximal local solution}). Consequently, the framework simultaneously accommodates such rough initial data and state-independent (possibly unbounded) diffusion operators, covering both (weighted) trace-class and cylindrical fBm. \rev{For example, it covers Dirac initial data if $d\le3$ and the drift is Lipschitz on $L^2(\mathcal O)$, see Remark~\ref{rmk:thm32}.}

We illustrate the abstract theory with SEEs having locally Lipschitz drifts, focusing on the stochastic Allen--Cahn equation. For standard Brownian motion ($H = \tfrac{1}{2}$), its global well-posedness and numerical approximation are well understood\rev{, see}~\cite{MR4019051,MR3986273,MR3372078,MR3795566,MR3977202,MR4140034,MR3984308,MR4200853,MR4200962,MR5047196}. Much less is known when this equation is driven by fBm. \rev{For drifts that are one-sided Lipschitz and of polynomial growth, Ding, Br\'ehier and Wang~\cite{DingBrehierWang2026} state global well-posedness on $(0,1)$ with additive cylindrical fBm for $H\in(\tfrac14,1)\setminus\{\tfrac12\}$ and continuous initial data, and analyze splitting schemes.} Recently, Zhang et al.~\cite{zhang2026optimal} derived space--time regularity and optimal error bounds for a full discretization in one space dimension with $H \in (\tfrac{1}{2},1)$. Their forcing is an additive $Q$-fBm with constant diffusion, where $Q$ commutes with $A$ and $\|A^{(\gamma-1)/2}Q^{1/2}\|_{\mathrm{HS}(L^2)} < \infty$ for some $\gamma \in (0,1]$, and they require regular, essentially bounded initial data with finite moments of all orders, namely $u_0 \in L^p(\Omega;D(A^{(2H+\gamma-1)/2})) \cap L^p(\Omega;L^\infty(\mathcal{O}))$ for every $p \ge 1$. Global existence and uniqueness have also been established for a related fourth-order model, the hybrid Cahn--Hilliard/Allen--Cahn equation~\cite{MR4704869}, but only for additive fractional-in-time, white-in-space noise with constant diffusion, $H \in (\tfrac{1}{2},1)$, $d < 4H$, and deterministic continuous initial data $u_0 \in L^p$ ($p > 3$). For the second-order problem, however, no unified global well-posedness theory yet simultaneously accommodates the rough regime $H \in (0,\tfrac{1}{2})$, time-dependent and possibly spatially rough (or initially singular) diffusion operators, and low-regularity initial data without moment conditions.

Theorem~\ref{thm: global wellposedeness of Allen Cahn} \rev{addresses} much of this gap on $\mathcal{O} \subset \mathbb{R}^d$, \rev{$d \in \{1,2,3\}$}. \rev{It allows} merely $\mathcal{F}_0$-measurable initial data $u_0 \in L^0(\Omega,\mathcal{F}_0;D(A^{\mu/2}))$, with $\mu = 0$ (that is, $L^2(\mathcal{O})$) for $d = 1$\rev{, $\mu>0$} for $d = 2$\rev{, and $\mu>\tfrac12$ for $d=3$}. For additive fBm with a time-dependent, Borel-measurable diffusion operator of spatial roughness order $\beta \ge 0$ \rev{(satisfying, if $H<\tfrac12$, the temporal regularity condition~\eqref{eq:asmp_diffusion_holder})}, global well-posedness holds whenever \rev{$\tfrac{d}{6} + \tfrac{\beta}{2} < H < 1$, that is, $H>\tfrac16+\tfrac\beta2$ ($d=1$), $H>\tfrac13+\tfrac\beta2$ ($d=2$) and $H>\tfrac12+\tfrac\beta2$ ($d=3$). In} particular, trace-class perturbations ($\beta = 0$) in one dimension are covered down to \rev{$H > \tfrac{1}{6}$}\rev{, see Table~\ref{tab:thresholds}}. Moreover, fractional-in-time, white-in-space noise with a time-dependent diffusion operator is admissible \rev{for $H \in (\tfrac{5}{12},1)$ if $d=1$ and for $H\in(\tfrac56,1)$ if $d=2$}. At $H = \tfrac{1}{2}$ in $d = 1$, this recovers global well-posedness for the same $L^0(\Omega,\mathcal{F}_0;L^2(\mathcal{O}))$ initial data under either spatially colored noise (\rev{$\beta < \tfrac{2}{3}$}, including trace-class noise $\beta = 0$) or space--time white noise with a time-dependent diffusion operator. \rev{Up to the endpoint, the lower bound $\mu>\tfrac{d-2}2$ for $d\in\{2,3\}$ is the critical exponent for the scaling of the cubic heat equation. For white noise in $d=1$, the range $H>\tfrac14$ in~\cite{DingBrehierWang2026} is larger, but it is obtained for continuous initial data and constant diffusion. Here $u_0$ is only in $L^2(\mathcal O)$ and the diffusion operator may depend on time.}

In addition, to prove our main results, we establish in Theorems~\ref{thm:Global-solution}--\ref{thm:pathwise-2} the global well-posedness and pathwise regularity \rev{(by the Da Prato factorization method, see Lemma~\ref{lem: pathwise diffusion estimates})} of mild solutions $u$ to SEE~\eqref{eq:SPDE} driven by additive fBm across the full range $H \in (0,1)$, allowing both rough initial data $u_0 \in L^0(\Omega,\mathcal{F}_0;D(A^{\mu/2}))$ (with \rev{$\mu\in\mathbb R$, possibly negative,} satisfying Assumption~\ref{asmp:parameter}) and a drift taking values in fractional-power spaces of negative order under a global Lipschitz condition with a singular weight. For comparison, Ding and Wang~\cite{MR4754726} \rev{treat multiplicative fBm} over the same range $H \in (0,1)$, assuming a globally Lipschitz nonlinearity with linear growth and initial data $u_0 \in L^p(\Omega;D(A^{\gamma/2}))$ with parameters $p \ge 2$, $\beta \in (0,1]$, and $\gamma \in [0,\beta)$ (in their notation). In contrast, our framework \rev{is restricted to additive noise, but it} allows initial data $u_0$ in negative-order fractional power spaces \rev{($\mu<0$)} and permits a singular weight in the global Lipschitz condition.

The remainder of the paper is organized as follows. In Section~\ref{sec:preliminaries}, we introduce the notation, function spaces, definitions, standing assumptions, and auxiliary lemmas used throughout our analysis. \rev{The estimates of the stochastic and the drift convolution are collected in Subsections~\ref{subsec:stoch_conv} and~\ref{subsec:drift_conv}.} Section~\ref{sec:main result} presents our main results and is divided into \rev{three parts}. In Subsection~\ref{subsec:Global wellposedness and regularity}, we establish the global well-posedness and pathwise regularity of mild solutions to~\eqref{eq:SPDE} under a globally Lipschitz drift. In Subsection~\ref{subsec:maximal local solution}, we prove the existence of a maximal local mild solution to~\eqref{eq:SPDE} together with a blow-up alternative. Finally, in Subsection~\ref{subsec: global wellposedness of Allen Cahn}, we prove the global well-posedness of the stochastic Allen--Cahn equation.

\section{Preliminaries}\label{sec:preliminaries}
We begin by recalling some basic definitions, notations, and well-known results that will be utilized in the subsequent work.
\subsection{Spaces and Operators}
Let $(V,\|\cdot\|_V, \langle\cdot,\cdot\rangle_V)$ and $(U,\|\cdot\|_U, \langle\cdot,\cdot\rangle_U)$ be two separable Hilbert spaces. We denote by $\mathcal{L}(U,V)$ the Banach space of all bounded linear operators from $U$ to $V$ (we write $\mathcal{L}(U)$ when $U=V$). Let $\mathcal{L}_1(U)$ denote the space of nuclear operators on $U$, and let $HS(U,V)$ denote the Hilbert space of Hilbert-Schmidt operators from $U$ to $V$, equipped with the inner product
\begin{equation}\label{eq:HS_inner_product}
\langle T, S\rangle_{HS} = \sum_{i=1}^\infty \langle Tf_i,Sf_i\rangle_V, \qquad \forall\,T,S \in HS(U,V),
\end{equation}
where $\{f_i\}_{i=1}^\infty$ is an arbitrary orthonormal basis of $U$. Note that the inner product in \rev{\eqref{eq:HS_inner_product}} is independent of the choice of basis. We denote the corresponding norm by $\|\cdot\|_{HS}$.

Let $Q \in \mathcal{L}(U)$ be a self-adjoint, positive semi-definite bounded linear operator, where either $Q\in\mathcal{L}_1(U)$ (trace-class noise) or $Q=I$ (cylindrical noise, i.e.\ noise that is white in space). We define the Hilbert space $U_0 := Q^\frac{1}{2}U$ and the space $\mathcal{L}_2^0 := HS(U_0, V)$, which is the space of all Hilbert-Schmidt operators from $U_0$ to $V$ endowed with the inner product 
\begin{equation}
\langle T, S\rangle_{\mathcal{L}_2^0} = \sum_{i=1}^\infty \langle TQ^\frac{1}{2}e_i,SQ^\frac{1}{2}e_i\rangle_V, \qquad \forall\,T,S \in \mathcal{L}_2^0,
\end{equation}
and the corresponding norm $\|\cdot\|_{\mathcal{L}_2^0}$.

Throughout this paper, we impose the following assumptions on the operator $A$: Let $A: D(A) \subset V \to V$ be a densely defined, unbounded, self-adjoint, and positive definite linear operator. We assume $A$ has a compact inverse, which guarantees the existence of an increasing sequence of eigenvalues 
\[
0 < \lambda_1 \le \lambda_2 \le \dots \le \lambda_n \to +\infty, 
\]
and an associated orthonormal basis of eigenvectors $\{e_n\}_{n=1}^\infty$ of $V$ such that $Ae_n = \lambda_ne_n$. 

Under these assumptions, $-A$ generates an analytic semigroup $\{S(t)\}_{t \ge 0}$ on $V$ \cite{MR710486, MR3154916}. The fractional powers of $A$ are defined through its spectral decomposition. For $s\ge 0$, we set
\[
\dot{V}^s := D(A^{\frac{s}{2}})
= \left\{x\in V : \sum_{n=1}^\infty \lambda_n^{s}\,\langle x,e_n\rangle_V^2 < \infty\right\},
\]
and, for $s\in\mathbb{R}$, we define
\begin{equation}
A^{\frac{s}{2}}x := \sum_{n=1}^{\infty} \lambda_n^{\frac{s}{2}}\, \langle x,e_n\rangle_V\, e_n,
\end{equation}
where $x\in\dot{V}^s$ if $s\ge 0$ and $x\in V$ if $s<0$. For $s<0$, the space $\dot{V}^s$ is defined as the completion of $V$ with respect to the norm $\|x\|_{\dot{V}^s}:=\|A^{\frac{s}{2}}x\|_V$, and $A^{\frac{s}{2}}$ extends uniquely to an isometry from $\dot{V}^s$ onto $V$. For every $s\in\mathbb{R}$, $\dot{V}^s$ is a Hilbert space with the inner product
\[
\langle x,y\rangle_{\dot{V}^s} := \langle A^{\frac{s}{2}}x, A^{\frac{s}{2}}y\rangle_V .
\]
For more details, we refer the reader to \cite{MR710486, MR3154916}. 
\begin{lemma}[Semigroup estimates~\cite{naik2026existence}]\label{lem:semigroup}
Let the operator \(A\) and the corresponding analytic \(C_0\)-semigroup
\(\{S(t)\}_{t\ge0}\) be as defined above. Then the following estimates hold:

\begin{itemize}
\item[(i)]
For any \(\gamma\in\mathbb{R}\), there exists a constant \(C>0\), depending on
\(\gamma\), such that
\[
\|A^{\gamma}S(t)\|_{\mathcal{L}(V)}
\le
Ct^{-\gamma^{+}},
\qquad
t>0,
\]
where, $\gamma^+ = \max(0,\gamma).$
\item[(ii)]
For any \(\rho\in[0,1]\), there exists a constant \(C>0\), depending on
\(\rho\), such that
\[
\|A^{-\rho}(I-S(t))\|_{\mathcal{L}(V)}
\le
Ct^{\rho},
\qquad
t>0.
\]

\item[(iii)]
For any \(\gamma\in\mathbb{R}\) and \(\rho\in[0,1]\), there exists a constant
\(C>0\), depending on \(\gamma\) and \(\rho\), such that
\[
\|A^{\gamma}(S(t)-S(s))\|_{\mathcal{L}(V)}
\le
C(t-s)^{\rho}s^{-(\gamma+\rho)^{+}},
\qquad
0<s<t.
\]
\item[(iv)] For any $\gamma\in \mathbb{R}$, there exist a constant $C>0$, depending on $\gamma$, such that
\[
\|A^{\gamma}\dot{S}(t)\|_{\mathcal{L}(V)} \le C\,t^{-(\gamma+1)^+}.
\]
\end{itemize}
\end{lemma}
\begin{proof}
   We omit the proofs of statements $(i)$, $(ii)$, $(iii)$, and $(iv)$ here, as they have already been established in \cite{naik2026existence}.
    
\end{proof}
\begin{lemma}\label{lem:beta_integrals}
    For any $t \in (0,T]$ and $\alpha, \beta \in \mathbb{R}$, the following integral properties hold\rev{, where $B(\cdot,\cdot)$ is the beta function}:
    \begin{enumerate}[(i)]
        \item If $\alpha> 0$ and $\beta > 0$, then
        \begin{equation}
            \int_0^t s^{\alpha-1}(t-s)^{\beta-1} \,ds = t^{\alpha+\beta-1} B(\alpha, \beta).
        \end{equation}
        
        \item If $1-\alpha-\beta > 0$ and $\beta  > 0$, then for any $s \in (0,t)$,
        \begin{equation}
            \int_s^t \tau^{\alpha-1}(\tau-s)^{\beta-1} \,d\tau \le s^{\alpha+\beta-1} B(1-\alpha-\beta, \beta).
        \end{equation}
    \end{enumerate}
\end{lemma}

\begin{proof}
  These results follow from straightforward integration. To establish $(i)$, we use the change of variables $s = tw$. For $(ii)$, we apply the substitution $\tau = \frac{s}{\theta}$.

\end{proof}
\subsection{Function space:}
Let $(X, \Vert{}\cdot\Vert{}_X)$ be a Banach space and $-\infty < a < b < \infty$. Denote by $C([a,b]; X)$ the Banach space of continuous $X$-valued functions on $[a,b]$ endowed with the supremum norm $\Vert{}\varphi\Vert{}_{C([a,b];X)} := \sup_{t \in [a,b]} \Vert{}\varphi(t)\Vert{}_X$, and by $C_b((a,b]; X)$ the space of bounded continuous $X$-valued functions on $(a,b]$ equipped with $\Vert{}\varphi\Vert{}_{C_b((a,b];X)} := \sup_{t \in (a,b]} \Vert{}\varphi(t)\Vert{}_X$. Given $\delta \in (0,1)$, let $C^{0,\delta}([a,b]; X)$ denote the Banach space of $\delta$-Hölder continuous functions on $[a,b]$ furnished with the norm
\[\Vert{}\varphi\Vert{}_{C^{0,\delta}([a,b];X)} := \Vert{}\varphi\Vert{}_{C([a,b];X)} + \sup_{s \neq t \in [a,b]} \frac{\Vert{}\varphi(t)-\varphi(s)\Vert{}_X}{\vert{}t-s\vert{}^\delta}. \]
Furthermore, we define the little Hölder space as
\[\mathring{C}^{0,\delta}([a,b];X) := \left\{ \varphi \in C^{0,\delta}([a,b];X) : \lim_{h\downarrow 0} \sup_{\substack{s,t \in [a,b] \\ 0 < \vert{}t-s\vert{} < h}} \frac{\Vert{}\varphi(t)-\varphi(s)\Vert{}_X}{\vert{}t-s\vert{}^\delta} = 0 \right\}, \]
which is a closed subspace of $C^{0,\delta}([a,b];X)$ and inherits separability whenever $X$ is separable.
\subsection{Fractional Brownian Motion}
Let $(\Omega, \mathcal{F}, \{\mathcal{F}_t\}_{t \in [0,T]}, \mathbb{P})$ be a filtered complete probability space satisfying the usual conditions (i.e., a normal filtration), with respect to which the Brownian motions introduced below are $\{\mathcal F_t\}$-Brownian motions. For $p \ge 2$ and a Banach space $(U, \|\cdot\|_U)$, we denote by $L^p(\Omega, \mathcal{F}_0; U)$ the Bochner space of $\mathcal{F}_0$-measurable, $U$-valued random variables endowed with the norm
\[
\|X\|_{L^p(\Omega, \mathcal{F}_0; U)} := \Big(\mathbb{E}\big[\|X\|_U^p\big]\Big)^{\frac{1}{p}} < \infty.
\]
Analogously, $L^0(\Omega, \mathcal{F}_0; U)$ denotes the space of equivalence classes of $\mathcal{F}_0$-measurable, $U$-valued random variables, where two random variables are identified if they coincide $\mathbb{P}$-almost surely.

\begin{defn}\label{def:fBm}
\rev{Let $H\in(0,1)$.} A \emph{fractional Brownian motion} (fBm) with Hurst parameter \rev{$H$ on $[0,T]$} is a centered Gaussian process \rev{$\beta^H=(\beta^H(t))_{t\in[0,T]}$ with continuous paths and covariance}
\begin{equation}\label{eq:fbm-cov}
\mathbb{E}\big[\beta^H(t)\beta^H(s)\big]=R_H(t,s) := \frac{1}{2}\Big(t^{2H} + s^{2H} - |t-s|^{2H}\Big), \qquad t, s \in [0,T].
\end{equation}
\end{defn}
{\color{revred}
\noindent For $H=\frac12$, $\beta^H$ is a standard Brownian motion. For every $H\in(0,1)$, an fBm is obtained from a standard $\{\mathcal F_t\}$-Brownian motion $\beta$ by
\begin{equation}\label{eq:fbm_integral}
\beta^{H}(t)=\int_{0}^{t}\mathcal{K}_{H}(t,s)\,d\beta(s),
\end{equation}
where $\mathcal K_H(t,s)=0$ for $s\ge t$ and, for $0<s<t\le T$,
\begin{equation}\label{eq:fbm_kernel}
\begin{gathered}
\mathcal{K}_{H}(t,s)=d_H\left[\left(\frac ts\right)^{H-\frac12}(t-s)^{H-\frac12}-\left(H-\frac12\right)s^{\frac12-H}\int_s^t\tau^{H-\frac32}(\tau-s)^{H-\frac12}\,d\tau\right],\\
d_H=\left(\frac{2H\,\Gamma(\frac32-H)}{\Gamma(H+\frac12)\,\Gamma(2-2H)}\right)^{\frac12}.
\end{gathered}
\end{equation}
In particular, $\mathcal K_{1/2}(t,s)=1$ for $0<s<t\le T$, and for $H\in(\frac12,1)$ an integration by parts reduces \eqref{eq:fbm_kernel} to the standard representation $\mathcal K_H(t,s)=(H-\frac12)d_H\,s^{\frac12-H}\int_s^t\tau^{H-\frac12}(\tau-s)^{H-\frac32}\,d\tau$. Indeed, $\int_0^{t\wedge s}\mathcal K_H(t,r)\mathcal K_H(s,r)\,dr=R_H(t,s)$, see, e.g., \cite{MR2130224,MR2200233}, so the process in \eqref{eq:fbm_integral} has the covariance \eqref{eq:fbm-cov}, and it has a continuous version by Kolmogorov's criterion. Throughout the paper, fBms are given by \eqref{eq:fbm_integral}.
}

We define the infinite-dimensional $U$-valued $Q$-fBm $B^H(t)$ as
\begin{equation}
B^H(t) := \sum_{i=1}^\infty \sqrt{q_i} \psi_i \beta^H_i(t),
\end{equation}
where $\{\beta_i^H\}_{i=1}^\infty$ is a sequence of independent one-dimensional
fractional Brownian motions and $\{(q_i,\psi_i)\}_{i=1}^\infty$ are the
eigenpairs of $Q$, with $\{\psi_i\}_{i=1}^\infty$ an orthonormal basis of $U$.
If $\operatorname{Tr}(Q)<\infty$, the series converges in $L^2(\Omega;U)$.
If $\operatorname{Tr}(Q)=\infty$, it does not converge in $U$, but it converges in
$L^2(\Omega;U_1)$ for every Hilbert space $U_1$ such that the embedding
$U_0\hookrightarrow U_1$ is Hilbert--Schmidt. In this case, $B^H$ is called a
cylindrical fBm.

Let $\mathcal{E}$ denote the space of step functions on $[0,T]$. We define $\mathcal{H}$ as the reproducing kernel Hilbert space (RKHS) obtained as the closure of $\mathcal{E}$ with respect to the inner product
\begin{equation}
\langle\mathbf{1}_{[0,t]},\mathbf{1}_{[0,s]}\rangle_{\mathcal{H}} = R_H(t,s), \qquad 0 \le s, t \le T.
\end{equation}
To relate $\mathcal{H}$ to the standard Lebesgue space $L^2([0,T])$, we introduce the linear operator $\mathcal{K}_{H,T}^* : \mathcal{E} \to L^2([0,T])$, defined for any $\psi \in \mathcal{E}$ by
\begin{equation}
(\mathcal{K}_{H,T}^*\psi)(s) := \mathcal{K}_H(T,s)\psi(s) + \int_s^T (\psi(\tau) - \psi(s)) \frac{\partial \mathcal{K}_H(\tau, s)}{\partial \tau} \,d\tau,
\end{equation}
where $\mathcal{K}_H$ is the Volterra kernel given in \eqref{eq:fbm_kernel}. For $0 < s < \tau \le T$, its partial derivative with respect to the first variable takes the form
\begin{equation}\label{eq:partial_kernal}
\frac{\partial \mathcal{K}_H(\tau, s)}{\partial \tau} = C_H \left(\frac{\tau}{s}\right)^{H - \frac{1}{2}} (\tau - s)^{H - \frac{3}{2}},
\end{equation}
where \rev{$C_H=\left(H-\frac12\right)d_H$, so that $C_H>0$ for $H>\frac12$ and $C_H<0$ for $H<\frac12$}.

In the well-posedness analysis of semilinear SEEs, the integrability properties of fractional noise depend critically on the regime of $H$. In particular, for $H > \frac{1}{2}$, the boundary term cancels out and the operator $\mathcal{K}_{H,T}^*$ reduces to
\begin{equation}\label{eq:K_star_H_greater}
(\mathcal{K}_{H,T}^*\psi)(s) = \int_s^T \psi(\tau) \frac{\partial \mathcal{K}_H(\tau, s)}{\partial \tau} \,d\tau.
\end{equation}
It is a classical result (see, e.g., \cite{MR2200233}) that $\mathcal{K}_{H,T}^*$ defines an isometry from $(\mathcal{E}, \|\cdot\|_{\mathcal{H}})$ into $L^2([0,T])$. By a standard density argument, $\mathcal{K}_{H,T}^*$ therefore extends uniquely to a linear isometry from $\mathcal{H}$ onto a closed subspace of $L^2([0,T])$.
\subsection{Stochastic integral with respect to fBm}

Because fractional Brownian motion lacks the semimartingale property for $H \neq \frac{1}{2}$, standard Itô calculus is inapplicable. To analyze semilinear SEEs subject to fractional noise, we construct the stochastic integral using Malliavin calculus techniques \cite{MR2200233, MR2399277, MR3201985}. Interpreting the integral as a divergence operator (Skorokhod integral) enables us to handle the non-martingale structure, rough sample paths, and infinite quadratic variation for $H \in (0, \frac{1}{2})$.
\vspace{0.5cm}

\noindent
Throughout this work, the parameter coefficients of the problem are assumed to satisfy the following conditions.
\begin{assumption}\label{asmp:parameter}
  For the remainder of this work, \rev{unless stated otherwise,} the parameters  $\mu,\nu,\alpha,\beta,\hat{\alpha},\hat{\beta}\in\mathbb{R}$ are assumed to satisfy
{\color{revred}
\begin{align*}
&\mu\le\nu,\qquad \nu+\alpha<2,\qquad \hat\alpha<1-\tfrac12\max\{\nu-\mu,\,\nu+\alpha\},\\
&0\le\hat\beta<H-\tfrac12(\nu+\beta)^+ .
\end{align*}}%
\end{assumption}
\begin{assumption}[\rev{Drift $F$}]\label{asmp:F}
\rev{Let $\mathcal P_T$ denote the predictable $\sigma$-algebra on $[0,T]\times\Omega$ and $\mathcal B(Y)$ the Borel $\sigma$-algebra of a topological space $Y$.} The non-linear drift coefficient $F: [0,T] \times \Omega \times \dot{V}^\mu \to \dot{V}^{-\alpha}$ is $(\mathcal{P}_T \otimes \mathcal{B}(\dot{V}^\mu)/ \mathcal{B}(\dot{V}^{-\alpha}))$-measurable\rev{, and there exist constants $L_1,L_2>0$ such that, $\mathbb P$-a.s.,}
\begin{equation}\label{eq:asmp_drift_bound}
\|F(t,0)\|_{\dot{V}^{-\alpha}} \le L_1 t^{-\hat{\alpha}}, \qquad t \in (0,T],
\end{equation}
\begin{equation}\label{eq:asmp_drift_Lipschtz}
\|F(t,u) - F(t,v)\|_{\dot{V}^{-\alpha}} \le L_2 t^{-\hat{\alpha}} \|u - v\|_{\dot{V}^\nu}, \qquad u, v \in \dot{V}^\nu, \quad t \in (0,T].
\end{equation}
\end{assumption}
\begin{assumption}[\rev{Diffusion $G$}]\label{asmp:G}
\rev{Let $\beta\in\mathbb R$ and $0\le\hat\beta<H$.} The diffusion mapping $G: [0,T] \to HS(U_0, \dot{V}^{-\beta})$ is Borel measurable\rev{, and there exists a constant $L_3>0$ such that}
\begin{equation}\label{eq:asmp_diffusion_bound}
    \|G(t)\|_{HS(U_0,\dot{V}^{-\beta})}\le L_3\,t^{-\hat{\beta}}\rev{,}\qquad t \in (0,T].
\end{equation}
{\color{revred}
If $H<\frac12$, assume in addition that there are $\kappa\in(\frac12-H,\frac12-\hat\beta)$ and $L_4>0$ such that
\begin{equation}\label{eq:asmp_diffusion_holder}
    \|G(t)-G(s)\|_{HS(U_0,\dot{V}^{-\beta})}\le L_4\,s^{-\hat{\beta}-\kappa}(t-s)^{\kappa},\qquad 0<s<t\le T.
\end{equation}
}
\end{assumption}
\begin{remark}
The structural assumptions on the drift , particularly the spatial low-regularity framework involving negative fractional-order spaces and temporal singularities at $t=0$, are directly adapted from the SEE framework introduced by Naik and Tripathi \cite{naik2026existence} and Andersson et al.\cite{MR4172830}.
\end{remark}
{\color{revred}
\begin{remark}\label{rmk:holder_needed}
Condition~\eqref{eq:asmp_diffusion_holder} holds for time-independent $G$ and for $G(t)=t^{-\hat\beta}G_0$. If it holds for some $\kappa$, then, by \eqref{eq:asmp_diffusion_bound}, it holds for every smaller positive exponent, with $L_4$ replaced by $\max\{2L_3,L_4\}$.
\end{remark}
}
\subsection{Solution space}
We introduce the Banach space $\mathbb{O}_p$ of predictable processes, which we consider the appropriate state space for the solution. Fixing $T>0$, $\lambda = \frac{\nu-\mu}{2} \ge 0$, and $p \ge 2$, we define the linear space 
\[
\mathbb{O}_p
:=
\Big\{
\varphi \in C\big([0,T];L^p(\Omega;\dot{V}^\mu)\big)
:
t^\lambda\varphi
\in
C_b\big((0,T];L^p(\Omega;\dot{V}^\nu)\big),
\ \text{and the process }
\{\varphi(t)\}_{t\in[0,T]}
\]\[
\text{ admits a }
\dot{V}^\mu\text{-valued predictable version}
\Big\},
\]

equipped with the norm

\[
\|\varphi\|_{\mathbb{O}_p}
:=
\sup_{t\in(0,T]}
\left(
\|\varphi(t)\|_{L^p(\Omega;\dot{V}^\mu)}
+
t^\lambda
\|\varphi(t)\|_{L^p(\Omega;\dot{V}^\nu)}
\right),
\]
where processes that are versions of each other are identified.

One can easily verify that $(\mathbb{O}_p,\Vert{}\cdot\Vert{}_{\mathbb{O}_p})$ forms a Banach space.
\subsection{\rev{The stochastic convolution}}\label{subsec:stoch_conv}
{\color{revred}
Since the noise is additive, it enters \eqref{eq:SPDE} only through the stochastic convolution
\begin{equation}\label{eq:z_def}
z(t):=\int_0^tS(t-s)G(s)\,dB^H(s),\qquad t\in[0,T],
\end{equation}
which depends only on $G$, $S$ and $B^H$. The results of this subsection require only Assumption~\ref{asmp:G}.

\noindent For $t_0\in[0,T)$ we also need the localized stochastic convolution
\begin{equation}\label{eq:localized_stochastic_convolution}
z^{t_0}(t):=\int_0^tS(t-s)\mathbf 1_{[t_0,T]}(s)G(s)\,dB^H(s),\qquad t\in[0,T],
\end{equation}
so that $z^0=z$, $\ z^{t_0}(t)=0$ for $t\le t_0$, and
\begin{equation}\label{eq:z_restart}
z(t)=S(t-t_0)z(t_0)+z^{t_0}(t),\qquad t_0\le t\le T .
\end{equation}
As fBm has stationary increments,
\begin{equation}\label{eq:shift}
\{z^{t_0}(t_0+r)\}_{r\in[0,T-t_0]}\quad\text{has the same law as}\quad\Bigl\{\int_0^rS(r-s)G(t_0+s)\,dB^H(s)\Bigr\}_{r\in[0,T-t_0]} .
\end{equation}
Moreover, $G(t_0+\cdot)$ satisfies Assumption~\ref{asmp:G} on $[0,T-t_0]$ with the same constants and, if $t_0>0$, also with $\hat\beta$, $L_3$, $L_4$ replaced by $0$, $L_3t_0^{-\hat\beta}$, $L_4t_0^{-\hat\beta}$.
}
\begin{lemma}[\rev{Moment bound}]\label{lem: diffusion estimation}
{\color{revred}
Let Assumption~\ref{asmp:G} hold, let $p\ge2$, and let $\eta\in\mathbb R$ with $(\eta+\beta)^+<2H-2\hat\beta$. Then there is a constant $C=C(H,\eta,\beta,\hat\beta,\kappa,p,L_3,L_4)$ such that, for all $t_0\in[0,T)$,
\begin{equation}\label{eq:lem36_i}
\|z^{t_0}(t)\|_{L^p(\Omega;\dot V^\eta)}\le C\,t^{\frac{2H-2\hat\beta-(\eta+\beta)^+}2},\qquad t\in(0,T].
\end{equation}
}
\end{lemma}
\begin{proof}
{\color{revred}
By \eqref{eq:shift}, it suffices to prove \eqref{eq:lem36_i} for $t_0=0$, because $z^{t_0}(t)=0$ for $t\le t_0$ and $t-t_0\le t$. Put $b:=(\eta+\beta)^+<2H-2\hat\beta$ and $\Phi(s):=A^{\frac\eta2}S(t-s)G(s)$. Since $G$ is deterministic, $z$ is Gaussian, and Theorem~7.10 of Hu~\cite{MR2130224} (where the Malliavin derivative terms vanish) gives
\[
\|z(t)\|_{L^p(\Omega;\dot{V}^\eta)}\le C_p\left(\int_0^t\left\|(\mathcal K^*_{H,t}\Phi)(s)\right\|^2_{HS(U_0,V)}ds\right)^\frac{1}{2}=:C_p\,I^{\frac12}.
\]
}
{\color{revred}
\par\medskip\noindent\textbf{Case 1:} Let $H\in(0,\frac12)$. By the definition of $\mathcal K^*_{H,t}$ and $(x+y)^2\le2x^2+2y^2$,
\begin{align*}
I&\le 2\int_0^t \mathcal K_H(t,s)^2\|\Phi(s)\|_{HS(U_0,V)}^2\,ds\\
&\quad+2\int_0^t\left(\int_s^t\|\Phi(\tau)-\Phi(s)\|_{HS(U_0,V)}\left|\frac{\partial\mathcal K_H(\tau,s)}{\partial\tau}\right|d\tau\right)^2ds
=:2I_1+2I_2 .
\end{align*}
}
 We estimate $I_1$ and $I_2$ separately. Beginning with $I_1$, we have
\begin{align*}
  I_1 &\le \rev{C}\int_0^t s^{-2\hat{\beta}}(t-s)^{-(\eta+\beta)^+}(\rev{\mathcal K_H}(t,s))^2ds.
\end{align*}

Using \eqref{eq:fbm_kernel} we have,

\[
\begin{aligned}
I_1
&\le
C\int_0^t s^{-2\hat{\beta}}(t-s)^{-(\eta+\beta)^+}
\Biggl[
\left(\frac{t}{s}\right)^{H-\frac12}(t-s)^{H-\frac12}
-\left(H-\frac12\right)
s^{\frac12-H}
\int_s^t
\tau^{H-\frac32}(\tau-s)^{H-\frac12}\,d\tau
\Biggr]^2
\,ds \\
&\le
Ct^{2H-1}
\int_0^t
s^{1-2\hat{\beta}-2H}
(t-s)^{2H-(\eta+\beta)^+-1}
\,ds  \\
&\qquad
+C\left(H-\frac12\right)^2
\int_0^t
s^{1-2H-2\hat{\beta}}
(t-s)^{-(\eta+\beta)^+}
\left[
\int_s^t
\tau^{H-\frac32}
(\tau-s)^{H-\frac12}
\,d\tau
\right]^2
\,ds \\
&=: I_{1,1}+I_{1,2}.
\end{aligned}
\]
From Lemma~\ref{lem:beta_integrals}~(i), we deduce
\begin{equation}\label{eq:lem_3.6_estimate_I_{1,1}}
I_{1,1} \le C\,B(2-2H-2\hat{\beta},\, 2H-(\eta+\beta)^+)t^{2H-(\eta+\beta)^+-\rev{2}\hat{\beta}}.
\end{equation}
Turning to $I_{1,2}$, \rev{part~(ii) of Lemma~\ref{lem:beta_integrals} bounds the inner integral by $s^{2H-1}B(1-2H,H+\frac12)$, so the integrand is at most $C\,s^{2H-1-2\hat\beta}(t-s)^{-(\eta+\beta)^+}$, and part~(i) (applicable since $\hat\beta<H$ and $(\eta+\beta)^+<2H<1$) gives}
\begin{equation}\label{eq:lem_3.6_estimate_I_{1,2}}
I_{1,2} \le C\,\left(H-\frac{1}{2}\right)^2 B\!\left(1-2H, H\rev{+}\frac{1}{2}\right)^2\rev{B\!\left(2H-2\hat\beta,\,1-(\eta+\beta)^+\right)}\,t^{2H-2\hat{\beta}-(\eta+\beta)^+}.
\end{equation}

Using equation \eqref{eq:lem_3.6_estimate_I_{1,1}} and \eqref{eq:lem_3.6_estimate_I_{1,2}} we have, for $H\in(0,\frac{1}{2})$,
\begin{equation}\label{eq:I_1_H_0_0.5}
I_1 \le C\,t^{2H-2\hat{\beta}-(\eta+\beta)^+}\rev{,\qquad C=C(H,\eta,\beta,\hat\beta,L_3).}
\end{equation}

{\color{revred}
Next, we bound $I_2$. For $0<s<\tau<t$ we split
\[
\Phi(\tau)-\Phi(s)=A^{\frac\eta2}\bigl(S(t-\tau)-S(t-s)\bigr)G(\tau)+A^{\frac\eta2}S(t-s)\bigl(G(\tau)-G(s)\bigr).
\]
Choose $\rho\in(\frac12-H,\,1-\frac b2)$, which is possible since $\frac b2<H<\frac12+H$. Here $t-\tau<t-s$, so Lemma~\ref{lem:semigroup}(iii) places the singularity at $t-\tau$, and with \eqref{eq:asmp_diffusion_bound}, \eqref{eq:asmp_diffusion_holder} we get
\[
\|\Phi(\tau)-\Phi(s)\|_{HS(U_0,V)}\le C(\tau-s)^\rho(t-\tau)^{-\frac b2-\rho}s^{-\hat\beta}+C(t-s)^{-\frac b2}s^{-\hat\beta-\kappa}(\tau-s)^\kappa .
\]
Since $(\tau/s)^{H-\frac12}\le1$, \eqref{eq:partial_kernal} gives $\left|\partial_\tau\mathcal K_H(\tau,s)\right|\le|C_H|(\tau-s)^{H-\frac32}$. As $\rho,\kappa>\frac12-H$ and $\frac b2+\rho<1$, the $\tau$-integrals converge and
\[
\int_s^t\|\Phi(\tau)-\Phi(s)\|\left|\partial_\tau\mathcal K_H(\tau,s)\right|d\tau
\le C s^{-\hat\beta}(t-s)^{H-\frac12-\frac b2}+C s^{-\hat\beta-\kappa}(t-s)^{\kappa+H-\frac12-\frac b2}.
\]
Squaring, integrating in $s$ and using Lemma~\ref{lem:beta_integrals}(i) with $2\hat\beta+2\kappa<1$ and $b<2H$,
\begin{equation}
I_2\le C\Bigl[B\bigl(1-2\hat\beta,\,2H-b\bigr)+B\bigl(1-2\hat\beta-2\kappa,\,2\kappa+2H-b\bigr)\Bigr]t^{2H-2\hat\beta-b}.
\end{equation}

\noindent\textbf{Case 2:} Let $H\in[\frac12,1)$. For $H=\frac12$, $\mathcal K^*_{H,t}$ is the identity and $I=\int_0^t\|\Phi(s)\|^2_{HS(U_0,V)}ds$, so the last line of \eqref{eq:I_1_H_0.5_1} holds. For $H>\frac12$, by the isometry property of $\mathcal K^*_{H,t}$ and the Hardy--Littlewood--Sobolev inequality (cf.~\cite{MR1822771}),
\begin{align}
\nonumber I&=H(2H-1)\int_0^t\!\!\int_0^t\langle\Phi(s),\Phi(r)\rangle_{HS(U_0,V)}|s-r|^{2H-2}\,ds\,dr
\le C\left(\int_0^t\|\Phi(s)\|_{HS(U_0,V)}^{\frac1H}ds\right)^{2H}\\
\label{eq:I_1_H_0.5_1}
&\le C\left(\int_0^t s^{-\frac{\hat\beta}{H}}(t-s)^{-\frac{b}{2H}}ds\right)^{2H}
= C\,B\!\left(1-\tfrac{\hat\beta}H,\,1-\tfrac b{2H}\right)^{2H}t^{2H-2\hat\beta-b},
\end{align}
which is finite because $\hat\beta<H$ and $b<2H$.
}
Combining \rev{both cases}, we obtain \rev{\eqref{eq:lem36_i}} for \rev{all} $H\in(0,1)$\rev{.}
\end{proof}
\begin{lemma}[\rev{H\"older continuity in $L^p(\Omega;\dot V^\eta)$}]\label{lem:diffusion holder continuity}
{\color{revred}
Let Assumption~\ref{asmp:G} hold, let $p\ge2$, $\eta\in\mathbb R$ and $t_0\in[0,T)$. Then
\begin{equation}
\|z^{t_0}(t)-z^{t_0}(s)\|_{L^p(\Omega;\dot V^\eta)}\le C|t-s|^\delta,\qquad 0\le s\le t\le T,
\end{equation}
in each of the following cases:
\begin{enumerate}
\item[(i)] $(\eta+\beta)^+<2H-2\hat\beta\ $ and $\ 0<\delta<H-\hat\beta-\frac{(\eta+\beta)^+}2$, with $C$ independent of $t_0$,
\item[(ii)] $t_0>0$, $\ (\eta+\beta)^+<2H\ $ and $\ 0<\delta<H-\frac{(\eta+\beta)^+}2$, with $C$ depending on $t_0$.
\end{enumerate}
In both cases $C$ also depends on $T,p,\eta,\delta,H,\beta,\hat\beta,\kappa,L_3,L_4$.
}
\end{lemma}
\begin{proof}
\rev{Since $z^{t_0}(s)=0$ for $s\le t_0$, we may assume $s\ge t_0$. By \eqref{eq:shift}, it suffices to prove (i) for $t_0=0$, and (ii) follows from (i) with $\hat\beta=0$, applied to $G(t_0+\cdot)$. Let $0<\gamma<2H-2\hat\beta-(\eta+\beta)^+$, so that in particular $\gamma<2$. Then}
\begin{align*}
&\|\rev{z^{t_0}}(t)-\rev{z^{t_0}}(s)\|_{L^p(\Omega,\dot{V}^\eta)} \\
&\qquad=
\left\|
\int_0^t
S(t-\tau)\mathbf{1}_{[t_0,T]}(\tau)G(\tau)\,dB^H(\tau)
-
\int_0^s
S(s-\tau)\mathbf{1}_{[t_0,T]}(\tau)G(\tau)\,dB^H(\tau)
\right\|_{L^p(\Omega,\dot{V}^\eta)} \\
&\qquad\le
\left\|
\int_s^t
S(t-\tau)\mathbf{1}_{[t_0,T]}(\tau)G(\tau)\,dB^H(\tau)
\right\|_{L^p(\Omega,\dot{V}^\eta)}  \\
&\qquad\quad+
\left\|
\int_0^s
\bigl(S(t-\tau)-S(s-\tau)\bigr)
\mathbf{1}_{[t_0,T]}(\tau)
G(\tau)\,dB^H(\tau)
\right\|_{L^p(\Omega,\dot{V}^\eta)} \\
&\qquad=: I+II.
\end{align*}
{\color{revred}
First, consider the term $II$. Since $S(t-\tau)-S(s-\tau)=(S(t-s)-I)S(s-\tau)$ for $\tau\le s$, Lemma~\ref{lem:semigroup}(ii) and \eqref{eq:lem36_i} with $\eta+\gamma$ in place of $\eta$ give
\begin{align}
\nonumber II&=\left\|\bigl(S(t-s)-I\bigr)\rev{z}(s)\right\|_{L^p(\Omega;\dot V^\eta)}
\le C(t-s)^{\frac\gamma2}\left\|\rev{z}(s)\right\|_{L^p(\Omega;\dot V^{\eta+\gamma})}\\
\label{eq:lem_3.7_II_estimate}
&\le C(t-s)^{\frac\gamma2}\,s^{\frac{2H-2\hat\beta-(\eta+\gamma+\beta)^+}{2}}\le C(H,\eta,\gamma,\beta,\hat\beta,p,L_3,L_4,T)\,(t-s)^{\frac\gamma2},
\end{align}
because $(\eta+\gamma+\beta)^+\le\gamma+(\eta+\beta)^+<2H-2\hat\beta$.
}
Next, we bound $(I)$. \rev{Here $I=\|z^{s}(t)\|_{L^p(\Omega;\dot V^\eta)}$, so \eqref{eq:shift} (with $t_0=s$) and \eqref{eq:lem36_i} yield}
\begin{equation}\label{eq:lem_3.7_I_estimate}
I \le C(H,\eta,\beta, \hat{\beta},p,L_3,\rev{L_4},T)(t-s)^\frac{2H-2\hat{\beta}-(\eta\rev{+}\beta)^+}{2}
\le C(T,H,\eta,\beta,\gamma, \hat{\beta},p,L_3,\rev{L_4},T)(t-s)^\frac{\gamma}{2}.
\end{equation}
Together, \eqref{eq:lem_3.7_II_estimate} and \eqref{eq:lem_3.7_I_estimate} yield the final bound
 \[
    \|\rev{z^{t_0}}(t)-\rev{z^{t_0}}(s)\|_{L^p(\Omega,\dot{V}^\eta)}\le C(T,p,\eta,\gamma,\hat{\beta},\beta,L_3,\rev{L_4})\,|t-s|^\frac{\gamma}{2},
    \]
    Choosing $\gamma = 2\delta$ yields the desired result, which concludes the proof.
\end{proof}
\begin{lemma}[\rev{Pathwise H\"older continuity}]\label{lem: pathwise diffusion estimates}
{\color{revred}
Let Assumption~\ref{asmp:G} hold, let $p\ge2$, $\eta\in\mathbb R$ and $t_0\in[0,T)$. Then
\[
z^{t_0}\in L^p(\Omega;\mathring{C}^{0,\delta}([0,T];\dot{V}^\eta))
\]
in each of the following cases:
\begin{enumerate}
\item[(i)] $(\eta+\beta)^+<2H-2\hat\beta\ $ and $\ 0<\delta<H-\hat\beta-\frac{(\eta+\beta)^+}2$,
\item[(ii)] $t_0>0$, $\ (\eta+\beta)^+<2H\ $ and $\ 0<\delta<H-\frac{(\eta+\beta)^+}2$.
\end{enumerate}
}
\end{lemma}
\begin{proof}
\rev{Since $z^{t_0}=0$ on $[0,t_0]$, by \eqref{eq:shift} it suffices to prove (i) for $t_0=0$, and (ii) follows from (i) with $\hat\beta=0$, applied to $G(t_0+\cdot)$. Let $q\ge p$, $\frac1q+\frac1{q'}=1$, and put $Y(s):=\int_0^s(s-\sigma)^{-\theta}S(s-\sigma)G(\sigma)\,dB^H(\sigma)$.}
\rev{We first bound the supremum.} Applying the Da Prato factorization method for \rev{$\frac1q<\theta<H-\hat\beta-\frac{(\eta+\beta)^+}2$} yields
\begin{align*}
&\mathbb{E} \left( \sup_{0 \le t \le T} \left\| \rev{z(t)} \right\|_{\dot{V}^\eta}^p \right) \\
&= \frac{|\sin(\theta\pi)|^p}{\pi^p} \mathbb{E} \left[ \sup_{0 \le t \le T} \left\| \int_0^t (t-s)^{\theta-1} S(t-s) \rev{Y(s)} \, ds \right\|_{\dot{V}^\eta}^p \right] \\
&\le \frac{|\sin(\theta\pi)|^p}{\pi^p} \mathbb{E} \left[ \sup_{0 \le t \le T} \left( \int_0^t \left\|(t-s)^{\theta-1} S(t-s)\right\|\left\| \rev{Y(s)}\right\|_{\dot{V}^\eta}   ds \right)^p \right],
\end{align*}

applying Hölder inequality we get,
\begin{align*}
&\le \frac{|\sin(\theta\pi)|^p}{\pi^p} \mathbb{E} \left[ \sup_{0 \le t \le T} \left\{ \left( \int_0^t \left\| \rev{Y(s)} \right\|^q_{\dot{V}^\eta} ds \right)^\frac{1}{q} \right.\right. \\
&\quad \left.\left. \times \left( \int_0^t \left\| (t-s)^{\theta-1} S(t-s) \right\|^{q'} ds \right)^{\frac{1}{q'}} \right\}^p \right] \\
&\le \frac{|\sin(\theta\pi)|^p}{\pi^p} \mathbb{E} \left[ \sup_{0 \le t \le T} \left\{ \left( \int_0^t \left\| \rev{Y(s)} \right\|^q_{\dot{V}^\eta} ds \right)^\frac{1}{q} \left( \int_0^t (t-s)^{(\theta-1)q'} ds \right)^{\frac{1}{q'}} \right\}^p \right] \\
&\le \frac{|\sin(\theta\pi)|^p}{\pi^p} \left(\frac{1}{(\theta - 1)q'+1}\right)^{\frac{p}{q'}} T^{\frac{p((\theta - 1)q'+1)}{q'}} \mathbb{E} \left[ \left( \int_0^T \left\| \rev{Y(s)} \right\|_{\dot{V}^\eta}^q ds \right)^\frac{p}{q} \right].
\end{align*}
Note that, we are taking $q'\to 1$ such that $H-\hat{\beta}>\theta>1-\frac{1}{q'}$.
Using Tonelli's theorem and Jensen’s inequality for a concave function we have,
\begin{align*}
&= \frac{|\sin(\theta\pi)|^p}{\pi^p} \left(\frac{1}{(\theta - 1)q'+1}\right)^{\frac{p}{q'}} T^{\frac{p((\theta - 1)q'+1)}{q'}}\left( \int_0^T \mathbb{E} \left[ \left\| \rev{Y(s)} \right\|_{\dot{V}^\eta}^q \right] ds\right)^\frac{p}{q}
\end{align*}
Let $
C_{\theta} = \frac{|\sin(\theta\pi)|^p}{\pi^p} \left(\frac{1}{(\theta - 1)q'+1}\right)^{\frac{p}{q'}} T^{\frac{p((\theta - 1)q'+1)}{q'}}.
$
Then, we have
\begin{align*}
  &\int_0^T\mathbb{E} \left[ \left\| \rev{Y(s)} \right\|_{\dot{V}^\eta}^q \right] ds\\
  &\qquad\quad\le \rev{C}\int_0^T\left(\int_0^s\|\rev{\mathcal K^*_{H,s}}(s-\sigma)^{-\theta}A^\frac{\eta+\beta}{2}S(s-\sigma)G(\sigma)\|^2_{HS(U_0,\dot{V}^{-\beta})}d\sigma\right)^\frac{q}{2}ds\\
  &\qquad\quad\le C\int_0^T s^{\frac{q}{2}(2H-(\eta+\beta)^+-2\theta-2\hat{\beta})}ds\\
  &\qquad\quad=C\,T^{\frac{q}{2}(2H-(\eta+\beta)^+-2\theta-2\hat{\beta})+1}.
\end{align*}
Since $H-\hat{\beta} >\theta>1-\frac{1}{q'}$ and $H>\hat{\beta}+\frac{(\eta+\beta)^+}{2}$, so we have,
\[
\frac{q}{2}(2H-(\eta+\beta)^+-2\theta-2\hat{\beta})+1>0.
\]
Therefore, it follows that
\begin{align*}
\mathbb{E} \left( \sup_{0 \le t \le T} \left\| \rev{z(t)} \right\|_{\dot{V}^\eta}^p \right) &\le C(p, \hat{\beta}, H, \beta, \eta) \, T^{\frac{p}{2}(2H-(\eta+\beta)^+-2\theta-2\hat{\beta})+\frac{p}{q}} < \infty.
\end{align*}

{\color{revred}
The bound for $\mathbb E\|Y(s)\|_{\dot V^\eta}^q$ used here follows as in Lemma~\ref{lem: diffusion estimation}, with $(s-\sigma)^{-\theta}S(s-\sigma)$ in place of $S(s-\sigma)$, i.e.\ with $(\eta+\beta)^+$ replaced by $(\eta+\beta)^++2\theta<2H-2\hat\beta$. In particular $Y\in L^q(\Omega;L^q(0,T;\dot V^\eta))$.

For the H\"older seminorm we use the factorization formula
\[
\rev{z}(t)=\frac{\sin(\theta\pi)}{\pi}\int_0^tk(t-r)Y(r)\,dr,\qquad k(r):=r^{\theta-1}S(r).
\]
By Lemma~\ref{lem:semigroup}, $\|k(r)\|_{\mathcal L(\dot V^\eta)}\le Cr^{\theta-1}$ and $\|k'(r)\|_{\mathcal L(\dot V^\eta)}\le Cr^{\theta-2}$. Hence, for $0\le s<t\le T$ and $h=t-s$, H\"older's inequality gives
\begin{align*}
\|\rev{z}(t)-\rev{z}(s)\|_{\dot V^\eta}
&\le C\|Y\|_{L^q(0,T;\dot V^\eta)}\left[\left(\int_0^{h}r^{(\theta-1)q'}dr\right)^{\frac1{q'}}+\left(\int_0^\infty\min\{r^{\theta-1},\,h\,r^{\theta-2}\}^{q'}dr\right)^{\frac1{q'}}\right]\\
&\le C\,h^{\theta-\frac1q}\,\|Y\|_{L^q(0,T;\dot V^\eta)} .
\end{align*}
Thus $z\in L^q(\Omega;C^{0,\theta-\frac1q}([0,T];\dot V^\eta))$. Given $0<\delta<H-\hat\beta-\frac{(\eta+\beta)^+}2$, choose $q\ge p$ large and $\theta$ such that $\delta<\theta-\frac1q$. Since $C^{0,\theta-\frac1q}\subset\mathring C^{0,\delta}$, this concludes the proof.
}
\end{proof}
\begin{cor}\label{cor:z_in_Op}
{\color{revred}
Let Assumption~\ref{asmp:G} hold, and let $\mu\le\nu$ and $(\nu+\beta)^+<2H-2\hat\beta$, where the last two conditions are satisfied under Assumption~\ref{asmp:parameter}. Then, for every $p\ge2$, Lemma~\ref{lem: diffusion estimation} and parts (i) of Lemmas~\ref{lem:diffusion holder continuity} and~\ref{lem: pathwise diffusion estimates} apply with every $\eta\le\nu$. In particular, $z\in L^p(\Omega;C([0,T];\dot V^\nu))$ and $z\in\mathbb O_p$ with
\begin{equation}\label{eq:z_Op_bound}
\|z\|_{\mathbb O_p}\le C\,T^{\frac{2H-2\hat\beta-(\nu+\beta)^+}2},
\end{equation}
where $C$ depends on $H,\mu,\nu,\beta,\hat\beta,\kappa,p,L_3,L_4$ and $T$.
}
\end{cor}
\begin{proof}
{\color{revred}
For $\eta\le\nu$ we have $(\eta+\beta)^+\le(\nu+\beta)^+<2H-2\hat\beta$, which gives the first assertion. Taking $\eta\in\{\mu,\nu\}$ in \eqref{eq:lem36_i} yields \eqref{eq:z_Op_bound}, and Lemma~\ref{lem:diffusion holder continuity}(i) gives the time continuity required in $\mathbb O_p$. As $z$ is adapted and continuous in $L^p(\Omega;\dot V^\mu)$, it has a predictable version.
}
\end{proof}
\subsection{\rev{The drift convolution}}\label{subsec:drift_conv}
\rev{For $u\in\mathbb O_p$ and $t_0\in[0,T)$ we define the drift convolution and its localized version by}
\begin{equation}\label{eq:JF_def}
\begin{aligned}
(\mathcal{J}_F u)(t) &:= \int_0^t S(t-s) F(s, u(s)) \, ds,\\
(\mathcal{J}_F^{t_0} u)(t) &:= \int_0^t S(t-s) \mathbf{1}_{[t_0,T]}(s) F(s, u(s)) \, ds,
\end{aligned}
\qquad t \in [0,T].
\end{equation}
\begin{lemma}\label{lem:drift estimmates}
Suppose that the nonlinearity $F$ satisfies Assumption~\rev{\ref{asmp:F}} and the governing parameters satisfy Assumption~\ref{asmp:parameter}.
Then, for any $u \in \mathbb{O}_p$, the following assertions hold:
\begin{enumerate}[(i)]
    \item The process $\mathcal{J}_F u$ belongs to $\mathbb{O}_p$ with the bound
    \begin{equation}
    \|\mathcal{J}_F u\|_{\mathbb{O}_p} \le C\left(1 + \|u\|_{\mathbb{O}_p}\right) T^{\frac{2 - 2\hat{\alpha} - (\nu + \alpha)^+}{2}},
    \end{equation}
    where $C = C(\mu, \nu, \alpha, \hat{\alpha}, p, L_1,\rev{L_2,}T) > 0$.

    \item \rev{For all $t_0\in[0,T)$,} $\eta \le \nu$ and $0 \le s \le t \le T$,
    \begin{equation}
    \|(\mathcal{J}_F^{t_0} u)(t) - (\mathcal{J}_F^{t_0} u)(s)\|_{L^p(\Omega; \dot{V}^\eta)} \le C \left(1 + \|u\|_{\mathbb{O}_p}\right) (t - s)^\delta,
    \end{equation}
    where $C = C(\delta, \eta,\mu, \nu, \alpha, \hat{\alpha}, p, L_1,\rev{L_2,}T) > 0$ and the Hölder exponent satisfies $0 < \delta < 1 - \rev{(\hat{\alpha}+\lambda)^+} - \frac{(\eta + \alpha)^+}{2}$ \rev{(when this is positive). If $t_0>0$, all $0<\delta<1-\frac{(\eta+\alpha)^+}{2}$ are admissible, with $C$ also depending on $t_0$}.
\end{enumerate}
\end{lemma}
\begin{proof}
The proof can be carried out using the exact same approach as in [\cite{naik2026existence}, Lemmas 3.1 and 3.2]\rev{, using $\|F(s,u(s))\|_{L^p(\Omega;\dot V^{-\alpha})}\le C(1+\|u\|_{\mathbb O_p})s^{-\hat\alpha-\lambda}$}, so we omit the details.
\end{proof}
\section{Main results}\label{sec:main result}
We present our main results in three parts: global well-posedness and
regularity under globally Lipschitz coefficients,  The maximal local solution under locally Lipschtiz coefficient, and Global wellposedness of Allen--Cahn equation using rough initial data. Note that throughout this paper, we choose $C$ as a generic constant. 

\subsection{Global Well-Posedness and Regularity under Globally Lipschitz Coefficients}\label{subsec:Global wellposedness and regularity}

We first show that the equation~(1.1)  admits a unique global mild solution for all $H\in (0,1)$ and
describe its space-time regularity when the drift and diffusion coefficients
are globally Lipschitz. \rev{With $z$ from \eqref{eq:z_def} and $\mathcal J_F$ from \eqref{eq:JF_def}, a mild solution of \eqref{eq:SPDE} is a predictable $\dot V^\mu$-valued process $u$ satisfying, for all $t\in[0,T]$,
\begin{equation}\label{eq:mild_z}
u(t)=S(t)u_0+(\mathcal J_Fu)(t)+z(t)\quad\mathbb P\text{-a.s.}
\end{equation}}
\begin{thm}\label{thm:Global-solution}
Suppose that Assumptions~\ref{asmp:parameter}\rev{, \ref{asmp:F} and~\ref{asmp:G}} hold. If $u_0 \in L^p(\Omega, \mathcal{F}_0; \dot{V}^\mu)$ for some $p \ge 2$, then:   
\begin{enumerate}
    \item[\emph{(i)}] There exist a unique mild solution $u\in\mathbb{O}_p$ to problem~\eqref{eq:SPDE}. Moreover, there exist a constant $C>0$, independent of $t$ \rev{and $u_0$ (but depending on $L_1,L_2,L_3,L_4$ and $T$)}, such that 
    \begin{equation}
        \|u\|_{\mathbb{O}_p} \le C(1+\|u_0\|_{L^p(\Omega,\dot{V}^\mu)}).
    \end{equation}
    \item[\emph{(ii)}]
    For any arbitrary $a\in(0,T),$ the mild solution $u$ exhibits local H\"older continuity in time with respect to $\dot{V}^{\nu}$-norm. Specially,
    \[
    u\in C^{0,\delta}([a,T];L^p(\Omega;\dot{V}^{\nu})),\quad 0<\delta<
\min\left\{H-\frac{(\nu+\beta)^+}{2},\,1-\frac{(\nu+\alpha)^+}{2}
\right\}.
    \]
    Furthermore, if the initial data possesses higher spatial regularity such that $\rev{u_0}\in L^p(\Omega; \dot{V}^{\mu+\epsilon})$ for some $0<\epsilon\le 1$, then the solution is globally H\"older continuous in time with respect to the \rev{$\dot{V}^\mu$-norm}:
    \[
    u\in C^{0,\delta_\epsilon}([0,T];L^p(\Omega;\dot{V}^\mu)),
    \]
    where the H\"older exponent satisfies
    \[
    0<\delta_\epsilon<
\min\left\{\frac{\epsilon}{2},\,H-\frac{(\mu+\beta)^+}{2}-\rev{\hat{\beta}},\,1-\frac{(\mu+\alpha)^+}{2} -\rev{(\hat{\alpha}+\lambda)^+}
\right\}.
    \]
\end{enumerate}
\end{thm}
\begin{remark}\label{rmk:thm32}
A few analytical observations regarding Theorem~\ref{thm:Global-solution} are in order:
\begin{enumerate}[(i)]
    \item \textbf{Connection to Brownian noise ($H=\frac{1}{2}$):} When $H = \frac{1}{2}$, the fractional noise reduces to standard Brownian motion. In this regime, Theorem~\ref{thm:Global-solution} recovers the existence, uniqueness, and temporal regularity results Theorem~2.1 of Naik and Tripathi \cite{naik2026existence}  for the case of additive noise.\\[0.5ex]
    \item \textbf{Parameter flexibility:} A key novelty of Theorem~\ref{thm:Global-solution} lies in the extended parameter range specified in Assumption~\ref{asmp:parameter}. In particular, allowing \rev{$\nu-\mu<2-2\hat\alpha$, independently of $H$,} provides a wider gap between the initial data regularity space $\dot{V}^\mu$ and the solution space $\dot{V}^\nu$, yielding sharp temporal H\"older exponent estimates across the entire regime $H \in (0,1)$.
    \item {\color{revred} \textbf{Example (drift vanishing at $t=0$, $\hat\alpha<0$):} Let $A=-\Delta$ with Dirichlet boundary conditions on a bounded smooth domain $\mathcal O\subset\mathbb R^d$, $V=L^2(\mathcal O)$, $q\ge0$, let $f:\mathbb R\to\mathbb R$ be Lipschitz continuous, and consider
\[
du+Au\,dt=t^qf(u)\,dt+G(t)\,dB^H(t),\qquad u(0)=u_0 ,
\]
with $F(t,u)=t^qf(u)$ extended by $0$ to $\dot V^\mu\setminus L^2(\mathcal O)$. Such time-weighted reaction terms are well known in blow-up theory, see~\cite{MeierCritical1990,QiCritical1998}. With $\nu=\alpha=0$, Assumption~\ref{asmp:F} holds with $\hat\alpha=-q$, and Assumption~\ref{asmp:parameter} becomes
\[
-2-2q<\mu\le0,\qquad 0\le\hat\beta<H-\tfrac12\beta^+ .
\]}
    \item {\color{revred} \textbf{Example (Dirac initial data):} In (iii) let $u_0=\delta_{x_0}$ with $x_0\in\mathcal O$. Then $u_0\in\dot V^\mu$ if and only if $\mu<-\frac d2$, so $u_0$ is admissible if and only if $d<4+4q$, and this for every $H>\hat\beta+\frac12\beta^+$.}
\end{enumerate}
\end{remark}
The next theorem establishes the pathwise spatial regularity and temporal H\"older continuity of the mild solution to problem~\eqref{eq:SPDE}, providing precise spatio-temporal regularity bounds for the solution paths.
\begin{thm}\label{thm:pathwise regularity}
   Let Assumptions of Theorem~\ref{thm:Global-solution} hold, Then there exists a positive constant $C$ and $C_a$ depending on $L_1$, \rev{$L_2$}, $L_3$\rev{, $L_4$, $p$, $T$} and the parameters \rev{($C_a$ also on $a$)} such that the mild solution $u$ to~\eqref{eq:SPDE} such that it satisfies the following regularity conditions:

\begin{enumerate}
    \item[{(i)}] \textbf{Continuity:} $u \in L^p(\Omega; \mathcal{C}([0,T]; \dot{V}^\mu))$, satisfying the bound
    \[
    \|u\|_{L^p(\Omega; {C}([0,T]; \dot{V}^\mu))} \le C\left(1 + \|u_0\|_{L^p(\Omega; \dot{V}^\mu)}\right).
    \]
    \item[{(ii)}] \textbf{Local H\"older regularity:} For any $a>0$, provided $0 < \delta < \min\left\{H-\frac{(\nu+\beta)^+}{2}, 1-\frac{1}{p}-\frac{(\nu+\alpha)^+}{2}\right\}$, $u \in L^p(\Omega; \mathring{C}^{0,\delta}([a,T]; \dot{V}^\nu))$ with the local estimate
    \[
    \|u\|_{L^p(\Omega; \mathring{C}^{0,\delta}([a,T]; \dot{V}^\nu))} \le \rev{C_a} \left(1 + \|u_0\|_{L^p(\Omega; \dot{V}^\mu)}\right).
    \]

    \item[{(iii)}] \textbf{Global H\"older regularity:} If the initial data possesses enhanced regularity $u_0 \in L^p(\Omega; \dot{V}^{\mu+\epsilon})$ for some $0 < \epsilon \le 1$, then for $(\mu+\alpha)^+<2-\frac{2}{p}$ and \[0 < \delta < \min\left\{\frac{\epsilon}{2},H-\hat{\beta}\rev{{}-{}}\frac{(\mu+\beta)^+}{2}, 1-\rev{(\hat{\alpha}+\lambda)^+}-\frac{(\mu+\alpha)^+}{2},1-\frac{1}{p}-\frac{(\mu+\alpha)^+}{2}\right\},\] it holds that $u \in L^p(\Omega; \mathring{C}^{0,\delta}([0,T]; \dot{V}^\mu))$. Moreover,
    \[
    \|u\|_{L^p(\Omega; \mathring{C}^{0,\delta}([0,T]; \dot{V}^\mu))} \le C \left(1 + \|u_0\|_{L^p(\Omega; \dot{V}^{\mu+\epsilon})}\right).
    \]
\end{enumerate}
\end{thm}
\begin{thm}\label{thm:pathwise-2}
   Let Assumptions~\rev{\ref{asmp:parameter}, \ref{asmp:F} and~\ref{asmp:G} hold} and $u_0\in L^0(\Omega,\mathcal{F}_0;\dot{V}^\mu)$. Then~\eqref{eq:SPDE} admits a unique mild solution $u$ whose sample path satisfying the following regularity results $\mathbb{P}-a.s.$ For any $0<a<T$ and $0 < \delta < \min\left\{H-\frac{(\nu+\beta)^+}{2}, 1\rev{{}-{}}\frac{(\nu+\alpha)^+}{2}\right\}$,
\begin{equation}\label{eq:thm_3.5_pathwise}
u \in C([0, T]; \dot{V}^\mu) \cap \mathring{C}^{0, \delta}([a, T]; \dot{V}^\nu)\qquad \text{with} \quad u(0)= u_0,\end{equation}
and 
\begin{equation}\label{eq: thm_3.5_u_to_0}
\lim_{t\downarrow0} t^\lambda\|u(t)\|_{\dot{V}^\nu}=0 \quad \text{\rev{whenever}}\quad \lambda:=\frac{\nu-\mu}{2}\rev{{}>0}.
\end{equation}
\end{thm}

\rev{With the estimates of Subsections~\ref{subsec:stoch_conv} and~\ref{subsec:drift_conv}, we are now ready to prove Theorem~\ref{thm:Global-solution}.}
\subsection*{Proof of Theorem~\rev{\ref{thm:Global-solution}}} Using \rev{Corollary~\ref{cor:z_in_Op} and Lemmas~\ref{lem:diffusion holder continuity} and~\ref{lem:drift estimmates}} \rev{and arguing} as in the proof of Theorem~2.1 in \cite{naik2026existence}\rev{,} we can conclude the proof. \rev{For the local H\"older estimate in (ii), put $t_0=\frac a2$ and write, for $t\in[a,T]$,
\[
u(t)=S(t-t_0)u(t_0)+(\mathcal J_F^{t_0}u)(t)+z^{t_0}(t).
\]
The first term is smooth on $[a,T]$, and the $t_0>0$ parts of Lemmas~\ref{lem:diffusion holder continuity} and~\ref{lem:drift estimmates} give the exponents without $\hat\alpha$, $\hat\beta$, $\lambda$.} \qed

\noindent
Now, to established the proof of Theorem~\ref{thm:pathwise regularity}, we \rev{need the pathwise regularity of the drift convolution $\mathcal{J}_F$, while that of $z$ is given by Lemma~\ref{lem: pathwise diffusion estimates}.}
{\color{revred}
\begin{lemma}\label{lem: pathwise drift estimates}
Let Assumptions~\ref{asmp:parameter}, \ref{asmp:F} and~\ref{asmp:G} hold, let $u_0\in L^p(\Omega,\mathcal F_0;\dot V^\mu)$, $p\ge2$, and let $u$ be the mild solution of \eqref{eq:SPDE}. Then
\begin{equation}\label{eq:pathwise_weighted}
\sup_{t\in(0,T]}\left(\|u(t)\|_{\dot V^\mu}+t^\lambda\|u(t)\|_{\dot V^\nu}\right)\le \Lambda:=C\left(1+\|u_0\|_{\dot V^\mu}+\sup_{t\in[0,T]}\|z(t)\|_{\dot V^\nu}\right)\quad\mathbb P\text{-a.s.}
\end{equation}
with a deterministic constant $C$. Moreover, for $\eta\le\nu$ and $0\le t_0<T$,
\[
\| \mathcal{J}^{t_0}_F u \|_{L^p(\Omega; \mathring{C}^{0,\delta}([0,T]; \dot{V}^\eta))} \le C\left(1 + \|u_0\|_{L^p(\Omega; \dot V^\mu)}\right)
\]
for $0<\delta<1-(\hat\alpha+\lambda)^+-\frac{(\eta+\alpha)^+}2$ if $t_0=0$, and for $0<\delta<1-\frac{(\eta+\alpha)^+}2$ (with $C$ depending on $t_0$) if $t_0>0$.
\end{lemma}
\begin{proof}
By Corollary~\ref{cor:z_in_Op}, $\sup_t\|z(t)\|_{\dot V^\nu}\in L^p(\Omega)$. For fixed $\omega$, by \eqref{eq:asmp_drift_Lipschtz}, the right-hand side of $u=S(\cdot)u_0+\mathcal J_Fu+z$ is a contraction, with a deterministic contraction constant, for the norm $\sup_{t\in(0,T]}e^{-\varrho t}(\|v(t)\|_{\dot V^\mu}+t^\lambda\|v(t)\|_{\dot V^\nu})$ if $\varrho$ is large. Its fixed point satisfies \eqref{eq:pathwise_weighted}, hence lies in $\mathbb O_p$, and equals $u$ by uniqueness. By \eqref{eq:asmp_drift_bound}, \eqref{eq:asmp_drift_Lipschtz} and \eqref{eq:pathwise_weighted}, $\|F(r,u(r))\|_{\dot V^{-\alpha}}\le C\Lambda r^{-\vartheta}$ with $\vartheta=(\hat\alpha+\lambda)^+<1$. With $k=\frac{(\eta+\alpha)^+}2$ and Lemma~\ref{lem:semigroup}, for $s<t$,
\[
\|(\mathcal J_Fu)(t)-(\mathcal J_Fu)(s)\|_{\dot V^\eta}\le C\Lambda\left(\int_s^t(t-r)^{-k}r^{-\vartheta}dr+(t-s)^{\delta}\int_0^s(s-r)^{-k-\delta}r^{-\vartheta}dr\right)\le C\Lambda(t-s)^\delta
\]
whenever $0<\delta<1-k-\vartheta$. Enlarging $\delta$ slightly gives the little H\"older property. If $t_0>0$, then $r^{-\vartheta}\le t_0^{-\vartheta}$ on the domain of integration and $\vartheta$ may be replaced by $0$.
\end{proof}
}
We are now ready to proof the main theorem establishing the pathwise regularity of the solution to \eqref{eq:SPDE}.

\subsection*{Proof of Theorem~\ref{thm:pathwise regularity}(i)} Let $\eta=\mu$ and $t_0=0$\rev{.}
\rev{Put $\mathcal J_0(t):=S(t)u_0$.} Since $u = \mathcal{J}_0 + \mathcal{J}_F\rev{u} + \rev{z}$, with \rev{Corollary~\ref{cor:z_in_Op} and Lemma~\ref{lem: pathwise drift estimates}} we have already established that $\mathcal{J}_F\rev{u}$ and $\rev{z} \in L^p(\Omega; {C}([0,T]; \dot{V}^\mu))$.

\noindent
Now we need only check that $\mathcal{J}_0 \in L^p(\Omega; {C}([0,T]; \dot{V}^\mu))$.

\noindent
Using the strong continuity of the analytic semigroup $\{S(t)\}$ and $u_0 \in L^p(\Omega; \dot{V}^\mu)$, we have:
\[
S(t)u_0 \in \mathcal{C}([0,T]; \dot{V}^\mu),
\]

now, we need to check:
\[
\| S(t)u_0 \|_{L^p(\Omega; \mathcal{C}([0,T]; \dot{V}^\mu))} \le C \|u_0\|_{L^p(\Omega; \dot{V}^\mu)}.
\]

For this,
\begin{align*}
\left( \mathbb{E} \left[ \| S(t)u_0 \|_{{C}([0,T]; \dot{V}^\mu)}^p \right] \right)^{1/p} &= \left( \mathbb{E} \left[ \sup_{t \in [0,T]} \| S(t)u_0 \|_{V^\mu}^p \right] \right)^{1/p} \\
&\le c \|u_0\|_{L^p(\Omega; \dot{V}^\mu)}.
\end{align*}

Bringing these results together, we conclude that $u \in L^p(\Omega; C([0,T]; \dot{V}^\mu))$ and
\[
\|u\|_{L^p(\Omega; {C}([0,T]; \dot{V}^\mu))} \le C \left(1 + \|u_0\|_{L^p(\Omega; \dot{V}^\mu)}\right).
\]
\subsection*{Proof of Theorem~\ref{thm:pathwise regularity}(ii)} For $a>0$ and $t,s \in [a,T]$, \rev{choose $\rho\in(\delta,1]$. For $s<t$, Lemma~\ref{lem:semigroup} gives, $\mathbb P$-a.s.,}
{\color{revred}
\begin{align*}
\|S(t)u_0 - S(s)u_0\|_{\dot{V}^\nu} &= \left\| A^{\lambda+\rho}S(s)\,A^{-\rho}(S(t-s)-I)u_0 \right\|_{\dot{V}^\mu}
\le C s^{-(\lambda+\rho)}(t-s)^{\rho}\|u_0\|_{\dot V^\mu}\\
&\le C a^{-(\lambda+\rho)}T^{\rho-\delta}(t-s)^{\delta}\|u_0\|_{\dot V^\mu}.
\end{align*}
Thus $\mathcal{J}_0 \in L^p(\Omega;\mathring{C}^{0,\delta}([a,T]; \dot{V}^\nu))$. With $t_0=\frac a2$ we have, on $[a,T]$,
\[
(\mathcal J_Fu)(t)+z(t)=S(t-t_0)\bigl[(\mathcal J_Fu)(t_0)+z(t_0)\bigr]+(\mathcal J_F^{t_0}u)(t)+z^{t_0}(t).
\]
The first term is estimated like $\mathcal J_0$, the others by the $t_0>0$ parts of Lemmas~\ref{lem: pathwise diffusion estimates} and~\ref{lem: pathwise drift estimates}. Hence
\[
u \in L^p(\Omega; \mathring{C}^{0,\delta}([a,T]; \dot{V}^\nu))\quad \text{and}\quad \|u\|_{L^p(\Omega; \mathring{C}^{0,\delta}([a,T]; \dot{V}^\nu))} \le C_a(1 + \|u_0\|_{L^p(\Omega; \dot{V}^\mu)}).
\]
}
\subsection*{Proof of Theorem~
\ref{thm:pathwise regularity} (iii)} For all $t,s \in [0,T]$, it holds that
 \begin{align*}
\sup_{t \neq s} \frac{\|S(t)u_0 - S(s)u_0\|_{\dot{V}^\mu}}{|t-s|^\delta} &= \sup_{\rev{s<t}} \frac{\left\| A^{\frac{-\epsilon}{2}} (S(t-s)-I)\rev{S(s)}u_0 \right\|_{\dot{V}^{\mu+\epsilon}}}{|t-s|^\delta} \\
&\le \rev{C}\|u_0\|_{\rev{\dot{V}^{\mu+\epsilon}}} \sup_{\rev{s<t}} |t-s|^{\rev{\frac{\epsilon}{2}}-\delta} \\
&\le C \|u_0\|_{\rev{\dot{V}^{\mu+\epsilon}}} \rev{\qquad\mathbb P\text{-a.s.}}
\end{align*}
Consequently, $\mathcal{J}_0 \in L^p(\Omega; C^{0,\delta}([0,T]; \dot{V}^\mu))$. Together with Lemmas~\ref{lem: pathwise diffusion estimates} and~\ref{lem: pathwise drift estimates}, this completes the proof.\qed

\noindent
In preparation for proving Theorem~\ref{thm:pathwise-2}, we once more collect a few preliminary lemmas.
\begin{lemma}\label{lem:pathwise estimates}
    Let Assumptions~\rev{\ref{asmp:parameter}, \ref{asmp:F} and~\ref{asmp:G} hold}. For $j \in \{1, 2\}$, let $u_j$ be a mild solution of \eqref{eq:SPDE} with initial data $u_{j, 0} \in L^0(\Omega, \mathcal{F}_0; \dot{V}^\mu)$. Furthermore, suppose $u_j$ satisfies the following pathwise regularity $\mathbb{P}$-almost surely: for any $t \in (0, T]$,
\begin{align}
u_j &\in C([0, T]; \dot{V}^\mu) \cap C((0, T]; \dot{V}^\nu) \quad \text{with } u_j(0) = u_{j, 0}  \\
&\lim_{t \downarrow  0} \| u_j(t) \|_{\lambda,t} = \| u_{j, 0} \|_{\dot{V}^\mu} 
\end{align}

\noindent Then, for all $t \in [0, T]$,
\[
\| u_2(t) - u_1(t) \|_{\lambda,t} = 0 \quad \mathbb{P}\text{-a.s. on } \Gamma,
\]
where $\Gamma := \{ \omega \in \Omega : \| u_{2, 0}(\omega) - u_{1, 0}(\omega) \|_{\dot{V}^\mu} = 0 \}$ is the event of coincident initial data, and the time-weighted norm $\|\cdot\|_{\lambda, \rev{t}}$ \rev{is defined in \eqref{eq:weghted_norm}} with $\lambda := \frac{\nu-\mu}{2}$.

\end{lemma}
\begin{proof}
     The result follows by an argument analogous to the proof of Lemma~3.6 in \cite{naik2026existence}, together with Lemma~3.5 therein.
\end{proof}
\begin{lemma}\label{lem:approximation for pathwise 2}
    For each $N\in \mathbb{N}$ and $p\ge2$, the localized stochastic initial value problem 
\begin{align*}
    &du^N(t)+Au^N(t)dt= F(t,u^N(t))dt+G(t)dB^H(t),\quad t\in(0,T]\\
    &u^N(0)=u^N_0:=\textbf{1}_{\Omega_N}u_0,\quad \Omega_N:= \{\omega\in\Omega: \|u_0(\omega)\|_{\dot{V}^\mu}\le N\}.
\end{align*}
\noindent admits a unique mild solution $u^N \in \mathbb{O}_p$ satisfying the following regularity properties $\mathbb{P}$-almost surely:
\begin{enumerate}
\item[(i)] For any $a > 0$ and $0 < \delta < \min\left\{H-\frac{(\nu+\beta)^+}{2}, 1\rev{{}-{}}\frac{(\nu+\alpha)^+}{2}\right\}$,
\[
u^N \in C([0, T]; \dot{V}^\mu) \cap C^{0, \delta}([a, T]; \dot{V}^\nu).
\]
\item[(ii)] for $\lambda := (\nu - \mu)/2 > 0$,
\[
\lim_{t \downarrow 0} t^\lambda \| u^N(t) \|_{\dot{V}^\nu} = 0.
\]
\end{enumerate}

\end{lemma}
\begin{proof}
    \noindent Since $\textbf{1}_{\Omega_N} u_0 \in L^\infty(\Omega; \dot{V}^\mu)$ for each $p \ge 2$, Theorem~\ref{thm:Global-solution} guarantees the existence of a unique mild solution $u^N \in \mathbb{O}_p$ satisfying, for all $t \in [0, T]$,
\begin{equation}\label{eq:approximation_mild_solution}
u^N(t) = S(t) u_0^N + \int_0^t S(t-\sigma) F(\sigma, u^N(\sigma)) \, d\sigma + \rev{z(t)} \quad \text{in } \dot{V}^\mu \quad \mathbb{P}\text{-a.s.} 
\end{equation}

\noindent Furthermore since $u^N \in \mathbb{O}_p$ for all $p \ge 2$, Theorem~\ref{thm:pathwise regularity}  ensures that $u^N$ exhibits the stated pathwise regularity in (i).

\noindent To establish (ii), we multiply both sides of \eqref{eq:approximation_mild_solution} by $t^\lambda$ and demonstrate that all three resulting terms on the right-hand side vanish as $t \downarrow 0$ $\mathbb{P}$-almost surely. Because $u_0^N(\omega) \in \dot{V}^\mu$ and \rev{$\dot{V}^\nu$ is dense in $\dot{V}^\mu$}, for any $\epsilon > 0$, there exists $v \in \dot{V}^\nu$ such that $\| u_0^N(\omega) - v \|_{\dot{V}^\mu} < \epsilon$.

\begin{align*}
t^\lambda \| S(t) u_0^N(\omega) \|_{\dot{V}^\nu} &\le t^\lambda \| S(t) (u_0^N(\omega) - v) \|_{\dot{V}^\nu} + t^\lambda \| S(t) v \|_{\dot{V}^\nu} \\
&\le C \| u_0^N(\omega) - v \|_{\dot{V}^\mu} + t^\lambda \| v \|_{\dot{V}^\nu}.
\end{align*}

\noindent Consequently, $\limsup_{t \downarrow 0} t^\lambda \| S(t) u_0^N(\omega) \|_{\dot{V}^\nu} \le C\epsilon$. Since $\epsilon > 0$ is arbitrary, we obtain
\begin{equation}\label{eq:intial_to_0}
\lim_{t \downarrow 0} t^\lambda \| S(t) u_0^N(\omega) \|_{\dot{V}^\nu} = 0.
\end{equation}
{\color{revred}
\noindent For the stochastic convolution, Assumption~\ref{asmp:parameter} gives $H-\hat\beta-\frac{(\nu+\beta)^+}2>0$, so Lemma~\ref{lem: pathwise diffusion estimates}(i) with $\eta=\nu$, $t_0=0$, together with $z(0)=0$, yields some $\delta>0$ and an a.s.\ finite \emph{random} variable $K$ with
\begin{equation}\label{eq:diffusion_to_0}
t^{\lambda} \|z(t)\|_{\dot{V}^\nu}\le K\, t^{\lambda+\delta}\longrightarrow0 .
\end{equation}
For the drift term, \eqref{eq:pathwise_weighted} gives $\|F(s,u^N(s))\|_{\dot V^{-\alpha}}\le C\Lambda s^{-\hat\alpha-\lambda}$ with $\Lambda<\infty$ a.s., hence by Lemma~\ref{lem:beta_integrals}(i)
\begin{equation}\label{eq:drift_to_0}
t^\lambda \| (\mathcal J_F u^N)(t) \|_{\dot{V}^\nu} \le C\Lambda\, t^{\lambda}\int_0^t(t-s)^{-\frac{(\nu+\alpha)^+}2}s^{-\hat\alpha-\lambda}ds= C\Lambda\, t^{1-\hat\alpha-\frac{(\nu+\alpha)^+}2}\longrightarrow0 .
\end{equation}
Combining \eqref{eq:intial_to_0}, \eqref{eq:diffusion_to_0} and \eqref{eq:drift_to_0}, we get
\[
\lim_{t \downarrow 0} t^\lambda \| u^N(t) \|_{\dot{V}^\nu} = 0.
\]
}
\end{proof}
\subsection*{Proof of Theorem~\ref{thm:pathwise-2}}
Since $ \Omega_N\subseteq \Omega_{N+1}$, invoking Lemmas~\ref{lem:pathwise estimates} and ~\ref{lem:approximation for pathwise 2} reveals that for almost all $\omega\in \cup_{N\in\mathbb{N}}\Omega_N$, there exist an index $N_\omega \in \mathbb{N}$ such that
\[
\|u^M(\cdot,\omega)-u^N(\cdot,\omega)\|_{C([0,T];\dot{V}^\mu)}= 0 \quad \text{for all}\,\,M,N\ge N_{\omega}.
\]
Thus $(u^N(\cdot,\omega))_{N\in\mathbb{N}}$ is a Cauchy sequence in $C([0,T];\dot{V}^\mu)$, and its limit $u^{N_\omega}(\cdot,\omega)=\lim_{N\to \infty}u^N(\cdot,\omega)$ exists. Moreover, since $\cup_{N\in\mathbb{N}}\Omega_N=\{\omega\in\Omega: \|u_0\|_{\dot{V}^\mu}\rev{{}<\infty}\}$ and $\mathbb{P}(\cup_{N\in\mathbb{N}}\Omega_N)=1,$ the process
\[
u:= \lim_{N\to\infty} u^N\quad \rev{\text{in }}C([0,T];\dot{V}^\mu)\,\, \mathbb{P}-a.s.
\]
is well defined. Because each $u^N$ is predictable, $u$ admits \rev{a predictable} version. Noting that $\mathbb{P}(\cup_{N\in\mathbb{N}}\Omega_N) = 1$, $\|u-u^N\|_{C([0,T];\dot{V}^\mu)}=0\, \mathbb{P}-a.s.$ on $\Omega_N$, and each $u^N$ satisfies the pathwise regularities of Lemma~\ref{lem:approximation for pathwise 2}, it follows that $u$ is a mild solution of \eqref{eq:SPDE} fulfilling regularity conditions \eqref{eq:thm_3.5_pathwise} and \eqref{eq: thm_3.5_u_to_0}. The uniqueness of the mild solution $u$ finally guaranteed by Lemma~\ref{lem:pathwise estimates}.\qed
\subsection{Maximal Local Solution under Locally Lipschitz Coefficients}\label{subsec:maximal local solution}

To extend the scope of our results, we relax the global Lipschitz condition in Assumption~\rev{\ref{asmp:F}} (see \eqref{eq:asmp_drift_Lipschtz}) to a local one. In physical and biological applications, core models of phase separation, pattern formation, and chemical kinetics (such as the Allen-Cahn, Cahn-Hilliard, and reaction-diffusion equations) typically involve polynomial nonlinearities, for example $F(u) = u - u^3$, which fail to be globally Lipschitz. To cover such systems, we assume that the \rev{drift $F$} in \eqref{eq:SPDE} \rev{is} Lipschitz continuous on bounded sets and impose the following hypothesis\rev{, which replaces Assumption~\ref{asmp:F}}:
\begin{assumption}[\rev{Locally Lipschitz drift $F$}]\label{asmp:local lipschtiz}
    \rev{The drift $F$ has the measurability property in Assumption~\ref{asmp:F} and satisfies \eqref{eq:asmp_drift_bound}. Furthermore, for every $R>0$ there exists a constant $L_2(R)>0$ such that, $\mathbb P$-a.s., for all $t\in(0,T]$,}
    \begin{equation}
        \|F(t,u)-F(t,v)\|_{\dot{V}^{-\alpha}}\le \rev{L_2(R)}\,t^{-\rev{(\hat{\alpha}+\lambda)}}\|u-v\|_{\lambda,t}
    \end{equation}
    for all $u,\,v\in\{\phi\in \dot{V}^\nu:\|\phi\|_{\lambda,t}\le R\}$\rev{, where} the time weighted norm is defined as
    \begin{equation}\label{eq:weghted_norm}
    \|u\|_{\lambda,t}:= \begin{cases}
        \|u\|_{\dot{V}^\mu} &:\text{if}\,\,t=0\,\,\text{or}\,\,\lambda=0\\
        \|u\|_{\dot{V}^\mu}+t^\lambda\|u\|_{\dot{V}^\nu}&:\text{if}\,\,\rev{0<t}\le T\,\,\text{and}\,\,\lambda>0.
    \end{cases}
    \end{equation}
\end{assumption}
{\color{revred}
\noindent Since $\|w\|_{\dot V^\nu}\le t^{-\lambda}\|w\|_{\lambda,t}$, condition \eqref{eq:asmp_drift_Lipschtz} implies
\begin{equation}\label{eq:weak_Lipschitz}
\|F(t,u)-F(t,v)\|_{\dot V^{-\alpha}}\le L_2\,t^{-(\hat\alpha+\lambda)}\|u-v\|_{\lambda,t},\qquad u,v\in\dot V^\nu,\ t\in(0,T].
\end{equation}
The proofs of Lemma~\ref{lem:drift estimmates} and of Subsection~\ref{subsec:Global wellposedness and regularity} use \eqref{eq:asmp_drift_Lipschtz} only through \eqref{eq:weak_Lipschitz}. Hence Lemma~\ref{lem:drift estimmates} and Theorems~\ref{thm:Global-solution}, \ref{thm:pathwise regularity} and~\ref{thm:pathwise-2} remain valid, with the same parameter ranges and H\"older exponents, if \eqref{eq:asmp_drift_Lipschtz} is replaced by the weaker condition \eqref{eq:weak_Lipschitz}.
}
\begin{thm}\label{thm:Local existence}
Suppose that  Assumptions~\rev{\ref{asmp:parameter}, \ref{asmp:G}} and~\ref{asmp:local lipschtiz} hold. Let
$u_0\in L^0(\Omega,\mathcal{F}_0;\dot{V}^{\mu}).$
Then, equation~\eqref{eq:SPDE} admits a unique mild solution
$(u,\tau_{\max})$ with explosion time $\tau_{\max}$ and a localizing
sequence of stopping times $(\tau_n)_{n\in\mathbb{N}}$ such that
$\tau_n\uparrow\tau_{\max}
\qquad \mathbb{P}\text{-a.s.}$
Moreover, for every $n\in\mathbb{N}$, the stopped process
$\{u(t\wedge\tau_n)\}_{t\in[0,T]}$
is a $\dot{V}^{\mu}$-valued predictable stochastic process satisfying
the following pathwise regularity $\mathbb{P}$-a.s.: for any $0<a<T$ and
$0<\delta<
\min\left\{
1-\frac{1}{2}(\nu+\alpha)^{+},
H-\frac{1}{2}(\nu+\beta)^{+}
\right\},$
one has
\[
u(\cdot\wedge\tau_n,\omega)
\in
C\left([0,T];\dot{V}^{\mu}\right)
\cap
\mathring{C}^{0,\delta}
\left([a,T];\dot{V}^{\nu}\right),
\qquad
u(0)=u_0, \quad \text{and}
\]
\[
\lim_{t\searrow0}\|u(t)\|_{\lambda,t}
=
\|u_0\|_{\dot{V}^{\mu}}
\qquad\text{on }\{\tau_n>0\},
\]
where the time-weighted norm $\|\cdot\|_{\lambda,t}$ is given in
\eqref{eq:weghted_norm}.

The solution $(u,\tau_{\max})$ is the unique maximal local mild
solution to~\eqref{eq:SPDE} in the sense that, for any other local mild solution
$(\widetilde{u},\widetilde{\tau})$ with the same pathwise regularity,
one has
$\widetilde{\tau}\leq\tau_{\max}
\qquad \mathbb{P}\text{-a.s.},$
and
\[
\|u(t)-\widetilde{u}(t)\|_{\lambda,t}=0
\qquad
\mathbb{P}\text{-a.s. on }
\{t<\tau_{\max}\wedge\widetilde{\tau}\}.
\]
Furthermore, the explosion time $\tau_{\max}$ satisfies
$\limsup_{t\uparrow\tau_{\max}}
\|u(t)\|_{\lambda,t}
=+\infty
\qquad
\mathbb{P}\text{-a.s. on }
\{\tau_{\max}<T\}.$
\end{thm}
To prepare for the proof of Theorem~\rev{\ref{thm:Local existence}}, we state and prove the following lemmas.
\begin{lemma}\label{lem:stopping time}
Suppose that Assumption~\ref{asmp:parameter} holds. For $j\in\{1,2\}$, let $u_j$ be a mild solution, with the pathwise regularity \eqref{eq:thm_3.5_pathwise}--\eqref{eq: thm_3.5_u_to_0}, to the stochastic evolution equation
\begin{equation}
\begin{aligned}
du_j(t) + Au_j(t)\,dt
&= F_j(t,u_j(t))\,dt + G_j(t)\,dB^H(t),
\qquad t\in(0,T],\\
u_j(0) &= u_0 \in L^0(\Omega,\mathcal{F}_0;\dot{V}^{\mu}),
\end{aligned}
\end{equation}
where the coefficients $F_j$ and $G_j$ satisfy Assumptions~\rev{\ref{asmp:local lipschtiz} and~\ref{asmp:G}, respectively}. Assume that there exists a constant $R>0$ such that, for every $t\in[0,T]$,
\begin{equation}
F_1(t,u)=F_2(t,u)
\qquad\text{and}\qquad
\rev{G_1(t)=G_2(t)}
\qquad\mathbb{P}\text{-a.s.}
\end{equation}
for all $u\in\dot{V}^{\nu}$ satisfying $\|u\|_{\lambda,t}\leq R$. Define the random times $\tau_j:\Omega\to[0,T]$ by
\[
\tau_j
:= T \wedge \inf\bigl\{t\in[0,T] : \|u_j(t)\|_{\lambda,t}>R\bigr\}
\qquad (\inf\varnothing:=\infty).
\]
Then $\tau_1$ and $\tau_2$ are stopping times satisfying $\tau_1=\tau_2$ $\mathbb{P}$-a.s., and for every $t\in[0,T]$,
\[
\|u_2(t)-u_1(t)\|_{\lambda,t}=0
\qquad \mathbb{P}\text{-a.s. on }\{t\leq\tau_1\}.
\]
\end{lemma}
\noindent
The next lemma establishes the uniqueness of the local mild solution.
\begin{lemma}\label{lem: uniqueness of the local solution}
Suppose that Assumptions~\ref{asmp:parameter}\rev{, \ref{asmp:G}} and~\ref{asmp:local lipschtiz} hold, and let $u_0\in L^0(\Omega,\mathcal{F}_0;\dot{V}^{\mu})$. For $j\in\{1,2\}$, let $(u_j,\tau_j)$ be a local mild solution to~\eqref{eq:SPDE} admitting a localizing sequence of stopping times $(\tau_j^N)_{N\in\mathbb{N}}$ with $\tau_j^N\uparrow\tau_j$ $\mathbb{P}$-a.s. Assume that, for every $N\in\mathbb{N}$, the stopped process $\{u_j(t\wedge\tau_j^N)\}_{t\in[0,T]}$ is a $\dot{V}^{\mu}$-valued predictable process satisfying $u_j(0)=u_0$ $\mathbb{P}$-a.s. together with the following pathwise properties $\mathbb{P}$-a.s.:
\begin{align*}
u_j(\cdot\wedge\tau_j^N) &\in C([0,T];\dot{V}^{\mu}) \cap C([a,T];\dot{V}^{\nu})
\qquad\text{for all } a\in(0,T),\\
\lim_{t\searrow 0} \|u_j(t)\|_{\lambda,t} &= \|u_0\|_{\dot{\rev{V}}^{\mu}}
\qquad\text{on } \{\tau_j^N>0\}.
\end{align*}
Then, for every $N\in\mathbb{N}$ and every $t\in[0,T]$,
\[
\|u_2(t)-u_1(t)\|_{\lambda,t}=0
\qquad \mathbb{P}\text{-a.s. on } \{t\leq\tau_1^N\wedge\tau_2^N\},
\]
and consequently, for every $t\in[0,T]$,
\[
\|u_2(t)-u_1(t)\|_{\lambda,t}=0
\qquad \mathbb{P}\text{-a.s. on } \{t<\tau_1\wedge\tau_2\}.
\]
\end{lemma}
The proofs of Lemmas \ref{lem:stopping time} and 
\ref{lem: uniqueness of the local solution} are detailed in Naik and Tripathi \cite{naik2026existence} and are therefore omitted here.
\subsection{Proof of Theorem~\ref{thm:Local existence}} Let us define the truncated problem of the equation~\eqref{eq:SPDE} with 
\begin{equation}\label{eq:truncated SPDE}
    \begin{cases}
        du_N(t)+Au_N(t)\rev{\,dt} = F_N(t,u_N(t))\,dt+ G(t)dB^H(t),&t\in(0,T]\\
        u_N(0)=u_0,
    \end{cases}
\end{equation}
where,
\[
F_N(t,u):= \begin{cases}
    F(t,u)&\text{if} \quad \|u\|_{\lambda,t}\le N\quad\mathbb{P}-a.s.\\
    F\left(t,\frac{Nu}{\|u\|_{\lambda,t}}\right)& \text{if}\quad \|u\|_{\lambda,t}>N\quad \mathbb{P}-a.s.
\end{cases}
\]
\rev{Since $u\mapsto u\min\{1,N/\|u\|_{\lambda,t}\}$ is Lipschitz continuous with constant $2$ in $\|\cdot\|_{\lambda,t}$, $F_N$ satisfies Assumption~\ref{asmp:F} with \eqref{eq:weak_Lipschitz} (with constant $2L_2(N)$) in place of \eqref{eq:asmp_drift_Lipschtz}.} Thus using Theorem~\rev{\ref{thm:pathwise-2}}, \eqref{eq:truncated SPDE} admits unique mild solution $u_N$, i.e., for all $t\in[0,T]$, $u_N$ satisfies,
\[
u_N(t) = S(t)u_0 + (\mathcal{J}_{F_N}u_N)(t) + \rev{z(t)}\quad \mathbb{P}-a.s.,
\]
and  the following pathwise regularity $\mathbb{P}-$a.s.: for any $a\in(0,T)$ and $0<\delta<\min\left\{1-\frac{(\nu+\alpha)^+}{2},H-\frac{(\nu+\beta)^+}{2}\right\}$
\begin{align}
    u_N&\in C([0,T];\dot{V}^\mu)\cap \mathring{C}^{0,\delta}([a,T];\dot{V}^\nu)\quad \text{with}\quad u_N(0)= u_0 \,\,\text{in}\,\,\dot{V}^\mu\\
    &\lim_{t\downarrow0}\|u_N(t)\|_{\lambda,t} = \|u_0\|_{\dot{V}^\mu}\quad \text{for}\quad \lambda:= \frac{\nu-\mu}{2}.
\end{align}
Applying Lemmas \ref{lem:stopping time} and \ref{lem: uniqueness of the local solution} and following the argument in the proof of Theorem~2.4 in Naik and Tripathi \cite{naik2026existence}, we obtain
\begin{equation}
    u(t):= \begin{cases}
        \lim_{N\to \infty}u_N(t) &:\mathbb{P}\text{-a.s. on the event }\rev{\bigcup_{N}\{t\le\tau_N\}}\\
        0 &:\text{otherwise},
    \end{cases}
\end{equation}
where
$\tau_{\max}:=\lim_{N\to\infty}\tau_N,$
and, for each $N\in\mathbb{N}$, the stopping time $\tau_N$ is defined by
\[
\tau_N
:=
T\wedge
\inf\left\{
t\in[0,T]:
\|u_N(t)\|_{\lambda,t}>N
\right\},
\]
such that $(u,\tau_{\max})$ is a unique maximal local mild solution to~\eqref{eq:SPDE} possessing the required pathwise regularity stated in~\eqref{eq:thm_3.5_pathwise}-\eqref{eq: thm_3.5_u_to_0} and
\[
\limsup_{t\uparrow\tau_{\max}}\|u(t)\|_{\lambda,t}
=+\infty,
\quad
\mathbb{P}\text{-almost surely on }\{\tau_{\max}<T\}.
\]

\subsection{Global well-posedness of the Stochastic Allen--Cahn Equation}\label{subsec: global wellposedness of Allen Cahn}
As an application of the preceding results, we consider the following stochastic
Allen--Cahn equation with a cubic nonlinearity, which is not globally
Lipschitz.
\begin{equation}
\begin{aligned}
\frac{\partial u}{\partial t}(t,x,\omega)
&= \Delta u(t,x,\omega) + u(t,x,\omega)
- u^3(t,x,\omega) \\
&\qquad\quad + g\bigl(t,x\bigr)
\frac{\partial B^H}{\partial t}(t,x,\omega),
\quad (t,x,\omega)\in(0,T]\times\mathcal{O}\times\Omega,
\\[2mm]
u(t,x,\omega)
&=0,
\qquad (t,x,\omega)\in(0,T]\times\partial\mathcal{O}\times\Omega,
\\[2mm]
u(0,x,\omega)
&=u_0(x,\omega),
\qquad (x,\omega)\in\mathcal{O}\times\Omega.
\end{aligned}
\label{eq:Allen-Cahn}
\end{equation}
where $\mathcal{O}\subset\mathbb{R}^d$ \rev{is a bounded domain with sufficiently regular boundary}, $B^H$ is a $Q-$fractional Brownian motion with Hurst parameter $H\in(0,1)$ defined on $V= L^2(\mathcal{O})$, $\rev{u_0}:\Omega\to \dot{V}^\mu$ is an $\mathcal{F}_0-$measurable random variable, and the diffusion coefficient
\[
g:[0,T]\times \mathcal{O}\to \mathbb{R},
\]
is Borel measurable satisfies 
\[
\sup_{\rev{(t,x)\in[0,T]\times\mathcal{O}}}|\rev{g(t,x)}|\le C_g\rev{,\ \ \text{and, if }H<\tfrac12,\ \sup_{x\in\mathcal O}|g(t,x)-g(s,x)|\le C_gs^{-\kappa}(t-s)^\kappa,\ \ 0<s<t\le T,}
\]
\rev{for some $\kappa\in(\frac12-H,\frac12)$.}
The operator $A:=-\Delta$ with the domain $\mathcal{D}(A)= H^2(\mathcal{O})\cap H^1_0(\mathcal{O})$ and one can verifie that $A:\mathcal{D}(A)\subset V\to V$ is densely defined self adjoint, positive definite with compact inverse linear operator which generates a family of fractional order spaces $\dot{V}^\gamma:= \mathcal{D}(\rev{A}^\frac{\gamma}{2})$ for $\gamma\in \mathbb{R}$. Let 
\[
\frac{d}{6}<\nu,\quad 0\le \alpha, \quad \text{and}\quad \alpha+3\nu\ge d
.\]
Then there exists $r\in(1,2]$ such that 
\[
\frac{1}{3r}\ge \frac{1}{2}-\frac{\nu}{d} \quad \text{and}\quad \frac{1}{r}\le \frac{1}{2}+\frac{\alpha}{d}
.\]
Consequently by Lemma~4.1\cite{naik2026existence} 
\[
\dot{V}^\nu\hookrightarrow L^{3r}(\mathcal{O})\quad \text{and}\quad L^r(\mathcal{O})\hookrightarrow \dot{V}^{-\alpha}.
\]
Let $f(y) = y-y^3$. Then for $\mu\le \nu$ the map 
\[
F:[0,T]\times \Omega\times \dot{V}^\mu\to \dot{V}^{-\alpha}\quad \text{such that}
\]
\begin{equation}
F(t,\omega,u):=
\begin{cases}
j_r\mathcal{N}_f(u), & u\in \dot{V}^\nu,\\
0, & u\in \dot{V}^\mu\setminus\dot{V}^\nu,
\end{cases}
\qquad
\forall (t,\omega,u)\in[0,T]\times\Omega\times\dot{V}^\mu,
\end{equation}
is a well-defined measurable map from the measurable space 
$\left(\Omega_T\times\dot{V}^{\mu},
\mathcal{P}_T\otimes\mathcal{B}(\dot{V}^{\mu})\right)$
to 
$\left(\dot{V}^{-\alpha},
\mathcal{B}(\dot{V}^{-\alpha})\right)$,

where
\[
j_r:L^r(\mathcal{O})\hookrightarrow\dot{V}^{-\alpha},
\]
is the canonical continuous embedding and
\[
\mathcal{N}_f:\dot{V}^{\nu}\to L^r(\mathcal{O}),
\qquad
\bigl(\mathcal{N}_f(u)\bigr)(x)=f(u(x)),
\]
denotes the Nemytskii operator. Follow the way of \cite{naik2026existence}, one can show it satisfies Assumption~\ref{asmp:local lipschtiz} \rev{with $\hat\alpha=\nu-\mu=2\lambda$, because
\[
\|u^3-v^3\|_{L^r}\le C\bigl(\|u\|_{\dot V^\nu}^2+\|v\|_{\dot V^\nu}^2\bigr)\|u-v\|_{\dot V^\nu}\le CR^2\,t^{-3\lambda}\|u-v\|_{\lambda,t}\quad\text{if }\|u\|_{\lambda,t},\|v\|_{\lambda,t}\le R,
\]
}under the parameter constraints
\begin{equation}\label{eq:cond_d12}
\begin{aligned}
\textnormal{(i)}\;\; & \nu \geq \mu, &
\textnormal{(ii)}\;\; & \nu > \frac{d}{6}, &
\textnormal{(iii)}\;\; & \alpha \geq 0, \\
\textnormal{(iv)}\;\; & 3\nu + \alpha \geq d, &
\textnormal{(v)}\;\; & \nu - \mu < \rev{\tfrac{2}{3}}, &
\textnormal{(vi)}\;\; & {}\rev{3\nu - 2\mu} + \alpha < 2.
\end{aligned}
\end{equation}
Next, setting
$U_0=Q^{1/2}(\rev{V}),$
we define the diffusion mapping
\[
G:[0,T]
\longrightarrow
HS(U_0,\dot{V}^{-\beta})\quad \text{such that for }\,\,t\in[0,T],
\]
\begin{equation}
G(\rev{t}):=\mathcal{M}_{\rev{g(t,\cdot)}},
\end{equation}
where
$\mathcal{M}_h:U_0\subset V\longrightarrow\dot{V}^{-\beta}$
denotes the multiplication operator defined by
\[
\mathcal{M}_h(\varphi)=h\varphi.
\]
\rev{$G$ satisfies Assumption~\ref{asmp:G}} with $\hat{\beta}=0$ and $\beta\geq0$
whenever $\operatorname{Tr}(Q)<\infty$. In the case
$Q=\rev{I}$, the same assumptions hold provided that $\beta>\frac{d}{2}.$ \rev{For the proof, see}~\cite{naik2026existence}.
\rev{With $A$, $F$ and $G$ as above, \eqref{eq:Allen-Cahn} takes the abstract form \eqref{eq:SPDE}.} Using Theorem~\ref{thm:Local existence}, \eqref{eq:Allen-Cahn} has unique maximal local mild solution. 
\rev{The main result of this subsection shows that this solution is global.}
\begin{thm}[\rev{Global well-posedness}]\label{thm: global wellposedeness of Allen Cahn}
{\color{revred}
Let $d\in\{1,2,3\}$, let $G$ satisfy Assumption~\ref{asmp:G} with some $\beta,\hat\beta\ge0$, and let $u_0\in L^0(\Omega,\mathcal F_0;\dot V^{\mu_0})$ with $\mu_0\ge0$ and $\mu_0>\frac{d-2}2$. If
\begin{equation}\label{eq:range_H}
H_*:=H-\frac\beta2-\hat\beta>\frac d6 ,
\end{equation}
then the stochastic Allen--Cahn equation~\eqref{eq:Allen-Cahn} has a unique global mild solution $u$.

More precisely, let
\begin{equation}\label{eq:cond_P}
\frac d6<\nu<\min\Bigl\{\frac{2(1+\mu_0)}3,\ H_*\Bigr\},\qquad \mu:=\min\{\mu_0,\nu\},\qquad \lambda:=\frac{\nu-\mu}2,\qquad \alpha:=(d-3\nu)^+,
\end{equation}
and let $z$ be as in \eqref{eq:z_def}. Then the maximal local mild solution of Theorem~\ref{thm:Local existence} satisfies $\tau_{\max}=T$ and, $\mathbb P$-a.s.,
\begin{enumerate}
\item[(i)] $z\in C([0,T];\dot V^{2\nu})$, $\ \lim_{t\downarrow0}\|u(t)\|_{\lambda,t}=\|u_0\|_{\dot V^\mu}$, and for all $0<a<T$
\[
u\in C([0,T];\dot V^\mu)\cap\mathring C^{0,\delta}([a,T];\dot V^\nu),\qquad 0<\delta<\min\Bigl\{1-\frac{\nu+\alpha}2,\ H-\frac{\nu+\beta}2\Bigr\},
\]
\item[(ii)] for every $\epsilon>0$ there is a constant $C$, independent of $u_0$, $z$ and $t$, such that
\begin{equation}\label{eq:apriori}
\|u(t)\|_{\lambda+\frac\epsilon2,t}^2\le C\Bigl(\|z(t)\|_{\dot V^{2\nu}}^2+\mathcal K(t)\Bigr),\qquad t\in(0,T],
\end{equation}
\begin{equation}\label{eq:K_def}
\mathcal K(t):=\|u_0\|_{\dot V^\mu}^2+\int_0^t\|z(s)\|_{\dot V^{2\nu}}^2\bigl(1+\|z(s)\|_{\dot V^{2\nu}}^2\bigr)\,ds .
\end{equation}
\end{enumerate}
}
\end{thm}
{\color{revred}
\noindent The next lemma shows that such $\nu$ exist and that Theorem~\ref{thm:Local existence} is applicable.
\begin{lemma}[Admissible parameters]\label{lem:admissible}
Let $d\in\{1,2,3\}$, $\beta,\hat\beta\ge0$, $\mu_0\ge0$, $\mu_0>\frac{d-2}2$ and $H_*>\frac d6$. Then there is $\nu$ with \eqref{eq:cond_P}, and for every such $\nu$ the parameters $\mu,\alpha$ from \eqref{eq:cond_P} and $\hat\alpha:=2\lambda$ satisfy \eqref{eq:cond_d12} and Assumption~\ref{asmp:parameter}. The same holds if $H_*$ is replaced by $2H_*$, both in the assumption $H_*>\frac d6$ and in \eqref{eq:cond_P}.
\end{lemma}
}
\begin{proof}
{\color{revred}
Since $\frac d6\le\frac12<\frac23\le\frac{2(1+\mu_0)}3$ and $\frac d6<H_*$, there is $\nu$ with \eqref{eq:cond_P}. We only use $\nu<2H_*$, so that $\nu<2$. Clearly $0\le\mu\le\nu$. Moreover,
\begin{equation}\label{eq:mu_nu}
\mu>\frac{d-2}2\qquad\text{and}\qquad \nu<\frac{2(1+\mu)}3 .
\end{equation}
The first inequality holds because $\mu_0>\frac{d-2}2$ and $\nu>\frac d6\ge\frac{d-2}2$ for $d\le3$. The second one is \eqref{eq:cond_P} if $\mu=\mu_0$, and it is equivalent to $\nu<2$ if $\mu=\nu$. By the choice of $\alpha$, conditions (iii) and (iv) in \eqref{eq:cond_d12} hold, and (vi) reads $\max\{d,3\nu\}-2\mu<2$, which is \eqref{eq:mu_nu}. Also $\nu-\mu<\frac{2-\mu}3\le\frac23$, which is (v). For $\hat\alpha=\nu-\mu$, (v) and (vi) give $\hat\alpha<1-\frac12\max\{\nu-\mu,\nu+\alpha\}$, and (vi) and $\mu\le\nu$ give $\nu+\alpha<2$. Finally, $\nu<2H_*$ means $\hat\beta<H-\frac12(\nu+\beta)$, and $\nu+\beta\ge0$.
}
\end{proof}
{\color{revred}
\begin{remark}[Local and global theory]
\label{rem:range_mu_d123}
By Lemma~\ref{lem: pathwise diffusion estimates}(i), $z\in C([0,T];\dot V^{\sigma})$ $\mathbb P$-a.s.\ for $0\le\sigma<2H_*$. The local theory (Theorem~\ref{thm:Local existence}) requires this for $\sigma=\nu$, i.e.\ $\nu<2H_*$, and the global theory for $\sigma=2\nu$, i.e.\ $\nu<H_*$. If $\mu_0\ge0$ and $\mu_0>\frac{d-2}2$, Lemma~\ref{lem:admissible} thus gives the conditions
\[
\text{local: } H_*>\frac d{12},\qquad\qquad \text{global: } H_*>\frac d6 .
\]
For $\hat\beta=0$ they are listed in Table~\ref{tab:thresholds}, where noise that is white in space corresponds to $\beta>\frac d2$ arbitrarily close to $\frac d2$.
\end{remark}
}
\begin{table}[ht]
\centering
\renewcommand{\arraystretch}{1.35}
\caption{\rev{Initial regularity $u_0\in\dot V^{\mu_0}$ and lower bounds for $H\in(0,1)$ if $\hat\beta=0$.}}\label{tab:thresholds}
\rev{\begin{tabular}{|c|c|c|c|c|c|}
\hline
 & & \multicolumn{2}{c|}{colored in space, $\beta\ge0$} & \multicolumn{2}{c|}{white in space}\\
\cline{3-6}
$d$ & $\mu_0$ & local & global & local & global\\
\hline
$1$ & $\mu_0\ge0$ & $\frac1{12}+\frac\beta2$ & $\frac16+\frac\beta2$ & $\frac13$ & $\frac5{12}$\\
$2$ & $\mu_0>0$ & $\frac16+\frac\beta2$ & $\frac13+\frac\beta2$ & $\frac23$ & $\frac56$\\
$3$ & $\mu_0>\frac12$ & $\frac14+\frac\beta2$ & $\frac12+\frac\beta2$ & -- & --\\
\hline
\end{tabular}}
\end{table}
\noindent
In order to prove \rev{Theorem~\ref{thm: global wellposedeness of Allen Cahn}} we require the following Lemma.
{\color{revred}
\begin{lemma}\label{lem: convergence of Yoshida approximation}
Let $\mu,\nu$ be as in Theorem~\ref{thm: global wellposedeness of Allen Cahn}, let $u_N$ be the solution of the truncated problem~\eqref{eq:truncated SPDE}, $v_N:=u_N-z$ and $f_N(t):=F_N(t,u_N(t))$. Let $R(m,A):=(m+A)^{-1}$ and
\[
v_{N,m}:=mR(m,A)v_N,\qquad \delta_m:=\bigl(mR(m,A)-I\bigr)f_N=-AR(m,A)f_N .
\]
Then $z\in C([0,T];\dot V^{2\nu})$ and, $\mathbb P$-a.s.\ for every $t_0\in(0,T)$, $u_N$ and $v_N$ are bounded in $L^6(\mathcal O)$ and $f_N$ is bounded in $L^2(\mathcal O)$ on $[t_0,T]$, $v_N\in H^1(t_0,T;L^2(\mathcal O))\cap L^2(t_0,T;\dot V^2)$,
\begin{equation}\label{eq:Yosida_ode}
v_{N,m}'(t)=-Av_{N,m}(t)+f_N(t)+\delta_m(t)\qquad\text{for a.e. }t\in(t_0,T),
\end{equation}
and, as $m\to\infty$, $\delta_m\to0$ in $L^2(t_0,T;L^2(\mathcal O))$ and $v_{N,m}\to v_N$ in $L^2(t_0,T;\dot V^2)\cap C([t_0,T];\dot V^1)$.
\end{lemma}
\begin{proof}
By \eqref{eq:cond_P}, $\nu<H_*$, i.e.\ $2\nu+\beta<2H-2\hat\beta$. So Lemma~\ref{lem: pathwise diffusion estimates}(i) applies with $\eta=2\nu>\nu$ and gives $z\in C([0,T];\dot V^{2\nu})$. As $2\nu>\frac d3$, we have $\dot V^{2\nu}\hookrightarrow L^6(\mathcal O)$, so $z\in C([0,T];L^6(\mathcal O))$.

To prove the bounds in $L^6(\mathcal O)$ and $L^2(\mathcal O)$, we write, for $0<t_1<t\le T$,
\begin{equation}\label{eq:vN_restart}
v_N(t)=S(t-t_1)v_N(t_1)+\int_{t_1}^tS(t-s)f_N(s)\,ds .
\end{equation}
The heat semigroup satisfies $\|S(t)\|_{\mathcal L(L^r,L^q)}\le Ct^{-\frac d2(\frac1r-\frac1q)}$ for $1\le r\le q\le\infty$. Hence, if $f_N$ is bounded in $L^r(\mathcal O)$ on $[t_1,T]$ for every $t_1>0$, for any $t_0\in(0,T]$, applying \eqref{eq:vN_restart} with $t_1\in(0,t_0)$ shows that $v_N$ is bounded in $L^q(\mathcal O)$ on $[t_0,T]$ whenever $q\ge r$ and $\frac1q>\frac1r-\frac2d$. Since $u_N\in C((0,T];\dot V^\nu)$ and $\nu>\frac d6$, there is $r_0\in(1,2)$ with $\dot V^\nu\hookrightarrow L^{3r_0}(\mathcal O)$, so $f_N$ is bounded in $L^{r_0}(\mathcal O)$ on $[t_1,T]$ for every $t_1>0$.

Suppose that $f_N$ is bounded in $L^{r_k}(\mathcal O)$ with $1<r_k<2$. If $\frac1{r_k}-\frac2d<\frac16$ (this is always the case for $d\le2$, and for $d=3$ it means $r_k>\frac65$), then $v_N$, and hence also $u_N=v_N+z$, is bounded in $L^6(\mathcal O)$, so $f_N$ is bounded in $L^2(\mathcal O)$ and we stop. Otherwise $d=3$ and $1<r_k\le\frac65$. In this case, $v_N$ and $u_N$ are bounded in $L^q(\mathcal O)$ for every $q\in(3,6)$ with $\frac1q>\frac1{r_k}-\frac23$, so $f_N$ is bounded in $L^{r_{k+1}}(\mathcal O)$ with $r_{k+1}=\frac q3$, and $1-\frac1{r_{k+1}}=1-\frac3q$ can be chosen larger than $2\bigl(1-\frac1{r_k}\bigr)$, since $3\bigl(1-\frac1{r_k}\bigr)$ is the limiting value. Hence $r_k>\frac65$ after finitely many iterations. In all cases $u_N$ and $v_N$ are bounded in $L^6(\mathcal O)$ and $f_N$ is bounded in $L^2(\mathcal O)$ on $[t_0,T]$ for every $t_0>0$.

It remains to prove \eqref{eq:Yosida_ode} and the convergences. Since $f_N$ is bounded in $L^2(\mathcal O)$ on $[t_1,T]$ for every $t_1>0$, \eqref{eq:vN_restart} yields $v_N(t_0)\in\dot V^1$, and maximal $L^2$-regularity gives $v_N\in H^1(t_0,T;L^2(\mathcal O))\cap L^2(t_0,T;\dot V^2)\hookrightarrow C([t_0,T];\dot V^1)$ with $v_N'+Av_N=f_N$. Applying $mR(m,A)$, which commutes with $A$, gives \eqref{eq:Yosida_ode}. The convergences follow from $\|mR(m,A)\|\le1$, $mR(m,A)x\to x$ and dominated convergence.
\end{proof}
}
\subsection{Proof of Theorem~\ref{thm: global wellposedeness of Allen Cahn}}
{\color{revred}
Since $\mu\le\mu_0$, we have $u_0\in L^0(\Omega,\mathcal F_0;\dot V^\mu)$, and by Lemma~\ref{lem:admissible}, Theorem~\ref{thm:Local existence} applies. Fix $0<t_0<T$ and set $w:=v_N+z=u_N$. With $0<c_N(t):=\min\{1,N/\|u_N(t)\|_{\lambda,t}\}\le1$ we have
\begin{equation}\label{eq:FN_explicit}
f_N=F_N(\cdot,u_N)=c_N\,w-c_N^3\,w^3 .
\end{equation}
Let $\eta\in\{0,\mu,\nu\}$, so that $0\le\eta<1$. By Lemma~\ref{lem: convergence of Yoshida approximation}, for a.e.\ $t\in(t_0,T)$,
\[
\frac{d}{dt}\|v_{N,m}\|_{\dot{V}^\eta}^2=-2\|v_{N,m}\|_{\dot V^{\eta+1}}^2+2\langle f_N,A^\eta v_{N,m}\rangle_{L^2}+2\langle\delta_m,A^\eta v_{N,m}\rangle_{L^2}.
\]
Since $2\eta\le2$, $A^\eta v_{N,m}$ is bounded in $L^2(t_0,T;L^2(\mathcal O))$ uniformly in $m$, while $\delta_m\to0$ in this space. Integrating in time and letting $m\to\infty$, we obtain for a.e.\ $t\in(t_0,T)$
\begin{equation}\label{eq:energy_eta}
\frac{d}{dt}\|v_N(t)\|_{\dot{V}^\eta}^2=-2\langle Av_N(t),v_N(t)\rangle_{\dot V^\eta}+2\langle F_N(t,v_N(t)+z(t)),A^\eta v_N(t)\rangle_{L^2}=:I_1+I_2 .
\end{equation}
}

We now proceed to the main estimate\rev{, first with $\eta=\nu$}. We examine $I_2$ first as follows:
{\color{revred}
\begin{align*}
 I_2 &=2c_N\langle v_N+z,\,A^\nu v_N\rangle_{L^2}-2c_N^3\langle (v_N+z)^3,\,A^\nu v_N\rangle_{L^2}\\
 &\le 3\|v_N(t)\|_{\dot{V}^\nu}^2 + \|z(t)\|_{\dot{V}^\nu}^2 +2c_N^3\,I_{2,1},\qquad I_{2,1}:=-\langle (v_N(t) + z(t))^3 , A^\nu v_N(t)\rangle _{L^2}.
\end{align*}
}
 To bound \rev{$I_{2,1}$}, \rev{note that $w(t)=v_N(t)+z(t)\in\dot V^{2\nu}\cap L^6(\mathcal O)$ for a.e.\ $t$}. Then
 \begin{align*}
     I_{2,1} &= - \langle [w(t)]^3, A^\nu w(t)\,\rangle_{L^2(\mathcal{O})} + \langle [w(t)]^3, \rev{A^\nu z(t)\,\rangle_{L^2(\mathcal O)}.}
 \end{align*}
\rev{By the Stroock--Varopoulos inequality \eqref{eq:SV} (cf.~\cite[Lemmas 5.1 and 5.4]{MR2954615}) with $C_\nu=\frac34$ and by H\"older's inequality,} we obtain
{\color{revred}
 \begin{align*}
     I_{2,1} &\le - C_\nu \|[w(t)]^2\|^2_{\dot{V}^\nu} + \|[w(t)]^3\|_{L^2}\|A^\nu z(t)\|_{L^2}
     = - C_\nu \|[w(t)]^2\|^2_{\dot{V}^\nu} + \|[w(t)]^2\|_{L^3}^{\frac32}\|z(t)\|_{\dot V^{2\nu}}.
 \end{align*}
}
 Now using the embedding \rev{$\dot V^\nu\hookrightarrow L^3(\mathcal O)$} with $\nu>\frac{d}{6}$ \rev{and Young's inequality with exponents $\frac43$ and $4$}, we have
 \begin{align}\label{eq:I21-final}
     I_{2,1}&\le - C_\nu \|[w(t)]^2\|^2_{\dot{V}^\nu} + C\|[w(t)]^2\|^\frac{3}{2}_{\dot{V}^\nu}\| \rev{z}(t)\|_{\dot{V}^{\rev{2\nu}}}
     \le C \|\rev{z}(t)\|^4_{\dot{V}^{\rev{2\nu}}}.
 \end{align}
{\color{revred}
Since $0<c_N\le1$ and the right-hand side is nonnegative, $2c_N^3I_{2,1}\le 2C\|z(t)\|_{\dot V^{2\nu}}^4$, independently of $N$. As $\|z\|_{\dot V^\nu}\le C\|z\|_{\dot V^{2\nu}}$, we get
}
 \begin{align}
   I_2 &\le \rev{3\|v_N(t)\|_{\dot{V}^\nu}^2} +C \|\rev{z}(t)\|_{\dot{V}^{\rev{2\nu}}}^2\big(1+ \|\rev{z}(t)\|_{\dot{V}^{\rev{2\nu}}}^2\big).
 \end{align}
 We now turn to $I_1$. Since
 \begin{align*}
     I_1 & = -2\langle A\rev{v_N}(t), \rev{v_N}(t)\,\rangle_{\dot{V}^\nu}= -2 \langle A^\frac{\nu+1}{2}\rev{v_N}(t), A^\frac{\nu+1}{2}\rev{v_N}(t)\,\rangle_{\rev{L^2}} = -2 \|\rev{v_N}(t)\|_{\dot{V}^{\nu+1}}^{\rev{2}} \rev{,}
 \end{align*}
\rev{collecting the estimates of $I_1$ and $I_2$ yields}
 \begin{equation}\label{eq: derivative bound of nu}
 \frac{d}{dt}\|\rev{v_N}(t)\|_{\dot{V}^\nu}^2 \le -2\|\rev{v_N}(t)\|_{\dot{V}^{\nu+1}}^{\rev{2}}+\rev{3\|v_N(t)\|_{\dot{V}^\nu}^2}+C\|\rev{z}(t)\|_{\dot{V}^{\rev{2\nu}}}^2\big(1+ \|\rev{z}(t)\|_{\dot{V}^{\rev{2\nu}}}^2\big).
 \end{equation}
 Now,
 \begin{align*}
     \frac{d}{dt}(t^{(2\lambda+\epsilon)}\|\rev{v_N}(t)\|_{\dot{V}^\nu}^2) &= (2\lambda+\epsilon)\,t^{(2\lambda+\epsilon)-1}\|\rev{v_N}(t)\|_{\dot{V}^\nu}^2+ t^{(2\lambda+\epsilon)}\frac{d}{dt}\|\rev{v_N}(t)\|_{\dot{V}^\nu}^2\\
&\le(2\lambda+\epsilon)\,t^{(2\lambda+\epsilon)-1}\|\rev{v_N}(t)\|_{\dot{V}^\nu}^2 \\
&\qquad+t^{(2\lambda+\epsilon)}\Big[-2\|\rev{v_N}(t)\|_{\dot{V}^{\nu+1}}^{\rev{2}}+\rev{3\|v_N(t)\|_{\dot{V}^\nu}^2}+C\|\rev{z}(t)\|_{\dot{V}^{\rev{2\nu}}}^2\big(1+ \|\rev{z}(t)\|_{\dot{V}^{\rev{2\nu}}}^2\big)\Big].
 \end{align*}
Using the interpolation inequality with $1\rev{{}>{}} \mu\ge0$, see (Exercise $5^*$ \cite{MR610244}), we obtain $\|v\|_{\dot{V}^\nu}\le \|v\|^{1-\theta}_{\dot{V}^\mu}\,\|v\|^\theta_{\dot{V}^{\nu+1}}$, for $\theta= \frac{\nu-\mu}{\nu+1-\mu}\in\rev{[0,1)}$. \rev{Note that $\frac1{1-\theta}=1+2\lambda$, so that $(2\lambda+\epsilon)-\frac1{1-\theta}=\epsilon-1>-1$.}
Using Young's inequality with exponents $p = \frac{1}{1-\theta}$ and $q= \frac{1}{\theta}$ with the splitting $t^{(2\lambda+\epsilon)-1} = (t^{(2\lambda+\epsilon)-1-(2\lambda+\epsilon)\theta})\cdot (t^{(2\lambda+\epsilon)})^\theta$ \rev{(for $\theta=0$ this is trivial)}, we have
\begin{align*}
(2\lambda+\epsilon)\,t^{(2\lambda+\epsilon)-1}\|\rev{v_N}(t)\|_{\dot{V}^\nu}^2
    &\le (2\lambda+\epsilon)\,t^{(2\lambda+\epsilon)-1}\|\rev{v_N}(t)\|^{2(1-\theta)}_{\dot{V}^\mu}\|\rev{v_N}(t)\|^{2\theta}_{\dot{V}^{\nu+1}}\\
    &\le \frac{1}{2}t^{(2\lambda+\epsilon)}\| \rev{v_N}(t)\|^2_{\dot{V}^{\nu+1}}+ C_{\lambda,\theta} t^{(2\lambda+\epsilon)-\frac{1}{1-\theta}}\|\rev{v_N}(t)\|^2_{\dot{V}^{\mu}}.
\end{align*}
Thus, we have
\begin{align*}
    \frac{d}{dt}(t^{(2\lambda+\epsilon)}\|\rev{v_N}(t)\|_{\dot{V}^\nu}^2)
    &\le C_{\lambda,\theta} t^{(2\lambda+\epsilon)-\frac{1}{1-\theta}}\|\rev{v_N}(t)\|^2_{\dot{V}^{\mu}}\\
    &\qquad +t^{(2\lambda+\epsilon)}\Big[\rev{3\|v_N(t)\|_{\dot{V}^\nu}^2}+C\|\rev{z}(t)\|_{\dot{V}^{\rev{2\nu}}}^2\big(1+ \|\rev{z}(t)\|_{\dot{V}^{\rev{2\nu}}}^2\big)\Big].
\end{align*}
\rev{Integrating from $t_0$ to $t$ and letting $t_0\downarrow0$ (note that $t_0^{2\lambda+\epsilon}\|v_N(t_0)\|_{\dot V^\nu}^2\to0$, since $t^\lambda\|v_N(t)\|_{\dot V^\nu}$ is bounded near $t=0$)}, we have
\begin{align}\label{eq:bound of weighted norm including nu}
  \nonumber  t^{(2\lambda+\epsilon)}\|\rev{v_N}(t)\|_{\dot{V}^\nu}^2
    &\le C_{\lambda,\theta}\int_0^t s^{(2\lambda+\epsilon)-\frac{1}{1-\theta}}\|\rev{v_N}(s)\|^2_{\dot{V}^{\mu}}\,ds \\
    &\qquad \rev{{}+ 3\int_0^t s^{(2\lambda+\epsilon)}\|v_N(s)\|_{\dot{V}^\nu}^2\,ds}+ C\int_0^t  s^{(2\lambda+\epsilon)} \|\rev{z}(s)\|_{\dot{V}^{\rev{2\nu}}}^2\big(1+ \|\rev{z}(s)\|_{\dot{V}^{\rev{2\nu}}}^2\big)\,ds.
\end{align}
{\color{revred}
It remains to bound $\|v_N\|_{\dot V^\mu}$. We show that in both cases below, with $\mathcal K$ from \eqref{eq:K_def} and $C$ independent of $N$,
\begin{equation}\label{eq:mu_bound}
\|v_N(t)\|_{\dot V^\mu}^2\le C\,\mathcal K(t),\qquad t\in[0,T].
\end{equation}
}
 \noindent
 \textbf{Case 1: $\mu= 0$.}
{\color{revred}
By \eqref{eq:energy_eta} with $\eta=0$ and \eqref{eq:FN_explicit},
\begin{align*}
    \frac{d}{dt}\|v_N(t)\|^2_{L^2}&=-2\|v_N(t)\|_{\dot V^1}^2+2\langle F_N(t,v_N(t)+z(t)),v_N(t)\rangle_{L^2}=I_1+I_2,\\
     I_2 &\le 3\|v_N(t)\|_{L^2}^2 + \|z(t)\|_{L^2}^2 +2c_N^3 I_{2,1},\qquad I_{2,1}:=-\langle (v_N(t) + z(t))^3 , v_N(t)\rangle _{L^2}.
 \end{align*}
}
\rev{With $w=v_N+z$} we obtain
\begin{align*}
    I_{2,1} &= -\langle [w(t)]^3, w(t)\rangle_{L^2(\mathcal{O})} + \langle [w(t)]^3, \rev{z}(t)\rangle_{L^2(\mathcal{O})} \\[1ex]
    &\le -\|w(t)\|_{L^4}^4 + \|[w(t)]^3\|_{L^{4/3}} \|\rev{z}(t)\|_{L^4} \\[1ex]
    &= -\|w(t)\|_{L^4}^4 + \|w(t)\|_{L^4}^3 \|\rev{z}(t)\|_{L^4}.
\end{align*}
 Applying Young's inequality, we obtain
\begin{align*}
    I_{2,1} &\le C\|\rev{z}(t)\|^4_{L^4}.
\end{align*}
Substituting this bound into $I_2$ \rev{and using $0<c_N\le1$}, we obtain
 \begin{align*}
     I_2&\le C\Big[\|\rev{v_N}(t)\|_{L^2}^2 + \|\rev{z}(t)\|_{L^2}^2+ \|\rev{z}(t)\|^4_{L^4}\Big].
 \end{align*}
\rev{Since $I_1\le0$, this yields}
 \begin{align*}
     \frac{d}{dt}\|\rev{v_N}(t)\|^2_{L^2} &\le C\Big[\|\rev{v_N}(t)\|_{L^2}^2 + \|\rev{z}(t)\|_{L^2}^2+ \|\rev{z}(t)\|^4_{L^4}\Big].
 \end{align*}
 Again applying Gr\"onwall's lemma, we have
 \begin{align}\label{eq:L2_bound}
 \|\rev{v_N}(t)\|^2_{L^2}
 &\le C\left[ \|\rev{u_0}\|^2_{L^2} +\int_0^t\left(\|\rev{z}(\rev{s})\|_{L^2}^2+ \|\rev{z}(\rev{s})\|^4_{L^4}\right)\,ds \right]\rev{,}
 \end{align}
\rev{where we again let $t_0\downarrow0$, using $v_N\in C([0,T];L^2(\mathcal O))$ and $v_N(0)=u_0$. Here $C$ depends on $T$ but not on $N$.}
\rev{Since $\dot V^{2\nu}\hookrightarrow L^6(\mathcal O)\hookrightarrow L^4(\mathcal O)$, this is \eqref{eq:mu_bound}.}

\noindent
\textbf{Case 2: $0<\mu\rev{{}\le{}}\nu$\rev{, $d\in\{1,2,3\}$}.}
{\color{revred}
We use \eqref{eq:energy_eta} with $\eta=\mu$. As above, with $w=v_N+z$ and \eqref{eq:SV} for $A^\mu$, $0<\mu<1$,
\[
-\langle w^3,A^\mu v_N\rangle_{L^2}\le-\tfrac34\|w^2\|_{\dot V^\mu}^2+|\langle w^3,A^\mu z\rangle_{L^2}| .
\]
For the last term we distinguish two cases.

\emph{(a) $\mu\ge\frac d6$.} As for $\eta=\nu$, and since $\mu\le\nu$,
\[
|\langle w^3,A^\mu z\rangle_{L^2}|\le\|w^2\|_{L^3}^{\frac32}\|z\|_{\dot V^{2\mu}}\le C\|w^2\|_{\dot V^\mu}^{\frac32}\|z\|_{\dot V^{2\nu}} .
\]

\emph{(b) $0<\mu<\frac d6$.} Put $\frac1p=\frac12-\frac\mu d$ and $\frac1q=\frac14+\frac{3\mu}{2d}$. Then $\frac3{2p}+\frac1q=1$, $\dot V^\mu\hookrightarrow L^p(\mathcal O)$ and $\dot V^{\frac d4-\frac{3\mu}2}\hookrightarrow L^q(\mathcal O)$, so H\"older's inequality gives
\[
|\langle w^3,A^\mu z\rangle_{L^2}|\le\|w^2\|_{L^p}^{\frac32}\|A^\mu z\|_{L^q}\le C\|w^2\|_{\dot V^\mu}^{\frac32}\|z\|_{\dot V^{\frac d4+\frac\mu2}}\le C\|w^2\|_{\dot V^\mu}^{\frac32}\|z\|_{\dot V^{2\nu}},
\]
because $\frac d4+\frac\mu2<\frac d3<2\nu$.

In both cases Young's inequality gives $-\langle w^3,A^\mu v_N\rangle_{L^2}\le C\|z\|_{\dot V^{2\nu}}^4$. Hence, exactly as in \eqref{eq: derivative bound of nu},
\[
\frac{d}{dt}\|v_N(t)\|_{\dot{V}^\mu}^2 \le 3\|v_N(t)\|_{\dot{V}^\mu}^2+C\|z(t)\|_{\dot V^{2\nu}}^2\bigl(1+\|z(t)\|_{\dot V^{2\nu}}^2\bigr),
\]
and Gr\"onwall's lemma (with $t_0\downarrow0$, $v_N\in C([0,T];\dot V^\mu)$ and $v_N(0)=u_0$) yields \eqref{eq:mu_bound}.

\medskip
\noindent\textbf{Conclusion.} We first prove \eqref{eq:apriori}. Since $\mathcal K$ is nondecreasing, inserting \eqref{eq:mu_bound} into \eqref{eq:bound of weighted norm including nu} gives
\begin{align*}
t^{2\lambda+\epsilon}\|v_N(t)\|_{\dot V^\nu}^2&\le C\int_0^ts^{\epsilon-1}\mathcal K(s)\,ds+3\int_0^ts^{2\lambda+\epsilon}\|v_N(s)\|_{\dot V^\nu}^2\,ds+C\mathcal K(t)\\
&\le C\mathcal K(t)+3\int_0^ts^{2\lambda+\epsilon}\|v_N(s)\|_{\dot V^\nu}^2\,ds ,
\end{align*}
and Gr\"onwall's lemma gives $t^{2\lambda+\epsilon}\|v_N(t)\|_{\dot V^\nu}^2\le C\mathcal K(t)$. Together with \eqref{eq:mu_bound}, $u_N=v_N+z$ and $\|z(t)\|_{\lambda+\frac\epsilon2,t}\le C\|z(t)\|_{\dot V^{2\nu}}$, this proves \eqref{eq:apriori} for $u_N$, with $C$ independent of $N$. Since $u=u_N$ on $[0,\tau_N]$ and $\tau_N\uparrow\tau_{\max}$, \eqref{eq:apriori} holds for $u$ on $(0,\tau_{\max})$.

It remains to show that $\tau_{\max}=T$. Fix $\omega$ outside a null set and $t_1\in(0,\tau_{\max})$. By Theorem~\ref{thm:Local existence}, $\|u(t)\|_{\lambda,t}$ is bounded on $[0,t_1]$. On $[t_1,\tau_{\max})$ it is bounded by \eqref{eq:apriori}, since $t^\lambda\le t_1^{-\frac\epsilon2}t^{\lambda+\frac\epsilon2}$ and $z\in C([0,T];\dot V^{2\nu})$. Hence $K:=\sup_{t<\tau_{\max}}\|u(t)\|_{\lambda,t}<\infty$, and the blow-up alternative in Theorem~\ref{thm:Local existence} gives $\tau_{\max}=T$. Moreover, $\tau_N=T$ for $N>K$: otherwise $\|u_N(\tau_N)\|_{\lambda,\tau_N}\ge N>K$ by continuity. Thus $u=u_N$ on $[0,T]$ for $N>K$, and (i) follows from the regularity of $u_N$.
}
\qed
\subsection{Acknowledgment} First author received financial support from the University Grants Commission (UGC), New Delhi, India, under  (Award / Ref. No. 241610142966).
\subsection{\rev{Appendix}}
{\color{revred}
\begin{lemma}[Stroock--Varopoulos inequality]\label{lem:appendix}
Let $0<\nu<1$ and $w\in\dot V^{2\nu}\cap L^6(\mathcal O)$. Then $w^2\in\dot V^\nu$ and
\begin{equation}\label{eq:SV}
\langle w^3,A^\nu w\rangle_{L^2}\ge\tfrac34\,\|w^2\|_{\dot V^\nu}^2 .
\end{equation}
\end{lemma}
}
\begin{proof}
{\color{revred}
Let $p_r(x,y)$ be the kernel of $e^{-rA}$ (the Dirichlet heat kernel) and $k_r(x):=1-\int_{\mathcal O}p_r(x,y)\,dy$. Then $p_r(x,y)=p_r(y,x)\ge0$ and $k_r\ge0$.
}
For $0 < \nu < 1$, Bochner's subordination formula for $A^\nu$ gives\rev{, for $u,v\in\dot V^\nu$,}
\begin{align*}
    \langle u, v \rangle_{\dot{V}^\nu}
    &= \langle A^{\nu/2} u, A^{\nu/2} v \rangle_{L^2}
     = \frac{\nu}{\Gamma(1-\nu)} \int_0^\infty r^{-1-\nu}
       \langle (I - e^{-rA}) u, v \rangle_{L^2} \, dr \\
    &= \frac{\nu}{\Gamma(1-\nu)} \int_0^\infty r^{-1-\nu}
       \Biggl[ \frac{1}{2} \iint_{\mathcal{O}\times\mathcal{O}}
       p_r(x,y)\bigl(u(x)-u(y)\bigr)\bigl(v(x)-v(y)\bigr)\,dx\,dy \\
    &\qquad\qquad\qquad\qquad\qquad
       + \int_{\mathcal{O}} k_r(x) u(x) v(x) \, dx \Biggr] dr.
\end{align*}
{\color{revred}
For $u=v$ all terms are nonnegative, and $u\in L^2(\mathcal O)$ belongs to $\dot V^\nu$ if and only if the right-hand side is finite.
}
For all $a, b \in \mathbb{R}$, the algebraic inequality
\rev{$a^2+ab+b^2\ge\frac34(a+b)^2$ gives}
{\color{revred}
\[
(a^3-b^3)(a-b)=(a^2+ab+b^2)(a-b)^2\ge\tfrac34(a^2-b^2)^2,
\]
}
while for the boundary/killing term we have \rev{$a^3\cdot a\ge\tfrac34(a^2)^2$}.
Applying these two bounds with $a = \rev{w(x)}$, $b = \rev{w(y)}$\rev{, we obtain for every $r>0$
\[
\langle(I-e^{-rA})w,w^3\rangle_{L^2}\ge\tfrac34\langle(I-e^{-rA})w^2,w^2\rangle_{L^2}\ge0 .
\]
Let $A^\nu_\varepsilon w:=\frac{\nu}{\Gamma(1-\nu)}\int_\varepsilon^\infty r^{-1-\nu}(I-e^{-rA})w\,dr$. By the spectral theorem, $A^\nu_\varepsilon w\to A^\nu w$ in $L^2(\mathcal O)$ as $\varepsilon\downarrow0$, and $w^3\in L^2(\mathcal O)$. Multiplying by $\frac{\nu}{\Gamma(1-\nu)}r^{-1-\nu}$, integrating over $(\varepsilon,\infty)$ and letting $\varepsilon\downarrow0$, by monotone convergence on the right-hand side, we obtain $w^2\in\dot V^\nu$ and \eqref{eq:SV}.}
\end{proof}

\bibliographystyle{plain}
\bibliography{a_1_Aman_references}

@article {MR1622583,
    AUTHOR = {Al\`os, Elisa and Nualart, David},
     TITLE = {An extension of {I}t\^o's formula for anticipating processes},
   JOURNAL = {J. Theoret. Probab.},
  FJOURNAL = {Journal of Theoretical Probability},
    VOLUME = {11},
      YEAR = {1998},
    NUMBER = {2},
     PAGES = {493--514},
      ISSN = {0894-9840,1572-9230},
   MRCLASS = {60H05 (60H07)},
  MRNUMBER = {1622583},
MRREVIEWER = {Daniel\ Ocone},
       DOI = {10.1023/A:1022692024364},
       URL = {https://doi.org/10.1023/A:1022692024364},
}

@article {MR1978896,
    AUTHOR = {Al\`os, Elisa and Nualart, David},
     TITLE = {Stochastic integration with respect to the fractional
              {B}rownian motion},
   JOURNAL = {Stoch. Stoch. Rep.},
  FJOURNAL = {Stochastics and Stochastics Reports},
    VOLUME = {75},
      YEAR = {2003},
    NUMBER = {3},
     PAGES = {129--152},
      ISSN = {1045-1129,1029-0346},
   MRCLASS = {60H07 (60G15 60H05)},
  MRNUMBER = {1978896},
MRREVIEWER = {Nicolas\ Privault},
       DOI = {10.1080/1045112031000078917},
       URL = {https://doi.org/10.1080/1045112031000078917},
}

@article {MR4172830,
    AUTHOR = {Andersson, Adam and Jentzen, Arnulf and Kurniawan, Ryan},
     TITLE = {Existence, uniqueness, and regularity for stochastic evolution
              equations with irregular initial values},
   JOURNAL = {J. Math. Anal. Appl.},
  FJOURNAL = {Journal of Mathematical Analysis and Applications},
    VOLUME = {495},
      YEAR = {2021},
    NUMBER = {1},
     PAGES = {Paper No. 124558, 33},
      ISSN = {0022-247X,1096-0813},
   MRCLASS = {35R60 (47N20 60H15)},
  MRNUMBER = {4172830},
       DOI = {10.1016/j.jmaa.2020.124558},
       URL = {https://doi.org/10.1016/j.jmaa.2020.124558},
}

@book {MR2387368,
    AUTHOR = {Biagini, Francesca and Hu, Yaozhong and \O ksendal, Bernt and
              Zhang, Tusheng},
     TITLE = {Stochastic calculus for fractional {B}rownian motion and
              applications},
    SERIES = {Probability and its Applications (New York)},
 PUBLISHER = {Springer-Verlag London, Ltd., London},
      YEAR = {2008},
     PAGES = {xii+329},
      ISBN = {978-1-85233-996-8},
   MRCLASS = {60G22 (60-02 60G15 60H05 60H07 60H30 93E20)},
  MRNUMBER = {2387368},
MRREVIEWER = {Ivan\ Nourdin},
       DOI = {10.1007/978-1-84628-797-8},
       URL = {https://doi.org/10.1007/978-1-84628-797-8},
}

@article {MR4019051,
    AUTHOR = {Br\'ehier, Charles-Edouard and Cui, Jianbo and Hong, Jialin},
     TITLE = {Strong convergence rates of semidiscrete splitting
              approximations for the stochastic {A}llen-{C}ahn equation},
   JOURNAL = {IMA J. Numer. Anal.},
  FJOURNAL = {IMA Journal of Numerical Analysis},
    VOLUME = {39},
      YEAR = {2019},
    NUMBER = {4},
     PAGES = {2096--2134},
      ISSN = {0272-4979,1464-3642},
   MRCLASS = {65L60 (65C50)},
  MRNUMBER = {4019051},
       DOI = {10.1093/imanum/dry052},
       URL = {https://doi.org/10.1093/imanum/dry052},
}

@article {MR3986273,
    AUTHOR = {Br\'ehier, Charles-Edouard and Gouden\`ege, Ludovic},
     TITLE = {Analysis of some splitting schemes for the stochastic
              {A}llen-{C}ahn equation},
   JOURNAL = {Discrete Contin. Dyn. Syst. Ser. B},
  FJOURNAL = {Discrete and Continuous Dynamical Systems. Series B. A Journal
              Bridging Mathematics and Sciences},
    VOLUME = {24},
      YEAR = {2019},
    NUMBER = {8},
     PAGES = {4169--4190},
      ISSN = {1531-3492,1553-524X},
   MRCLASS = {65M75 (35K91 35R60 60H15 60H35 82C26)},
  MRNUMBER = {3986273},
       DOI = {10.3934/dcdsb.2019077},
       URL = {https://doi.org/10.3934/dcdsb.2019077},
}

@article {MR4200962,
    AUTHOR = {Cai, Meng and Gan, Siqing and Wang, Xiaojie},
     TITLE = {Weak convergence rates for an explicit full-discretization of
              stochastic {A}llen-{C}ahn equation with additive noise},
   JOURNAL = {J. Sci. Comput.},
  FJOURNAL = {Journal of Scientific Computing},
    VOLUME = {86},
      YEAR = {2021},
    NUMBER = {3},
     PAGES = {Paper No. 34, 30},
      ISSN = {0885-7474,1573-7691},
   MRCLASS = {65M70 (35Q74 60H15 60H35 65M12)},
  MRNUMBER = {4200962},
MRREVIEWER = {Sanda\ Micula},
       DOI = {10.1007/s10915-020-01378-8},
       URL = {https://doi.org/10.1007/s10915-020-01378-8},
}

@article {MR2803093,
    AUTHOR = {Caraballo, T. and Garrido-Atienza, M. J. and Taniguchi, T.},
     TITLE = {The existence and exponential behavior of solutions to
              stochastic delay evolution equations with a fractional
              {B}rownian motion},
   JOURNAL = {Nonlinear Anal.},
  FJOURNAL = {Nonlinear Analysis. Theory, Methods \& Applications. An
              International Multidisciplinary Journal},
    VOLUME = {74},
      YEAR = {2011},
    NUMBER = {11},
     PAGES = {3671--3684},
      ISSN = {0362-546X,1873-5215},
   MRCLASS = {60H15 (35A01 35B40 35R60 60G22)},
  MRNUMBER = {2803093},
MRREVIEWER = {Christian\ F.\ Roth},
       DOI = {10.1016/j.na.2011.02.047},
       URL = {https://doi.org/10.1016/j.na.2011.02.047},
}

@article {MR3984308,
    AUTHOR = {Cui, Jianbo and Hong, Jialin},
     TITLE = {Strong and weak convergence rates of a spatial approximation
              for stochastic partial differential equation with one-sided
              {L}ipschitz coefficient},
   JOURNAL = {SIAM J. Numer. Anal.},
  FJOURNAL = {SIAM Journal on Numerical Analysis},
    VOLUME = {57},
      YEAR = {2019},
    NUMBER = {4},
     PAGES = {1815--1841},
      ISSN = {0036-1429,1095-7170},
   MRCLASS = {60H35 (60H15 65M12 65M60 65M75)},
  MRNUMBER = {3984308},
MRREVIEWER = {Minoo\ Kamrani},
       DOI = {10.1137/18M1215554},
       URL = {https://doi.org/10.1137/18M1215554},
}

@article {MR4200853,
    AUTHOR = {Cui, Jianbo and Hong, Jialin and Sun, Liying},
     TITLE = {Weak convergence and invariant measure of a full
              discretization for parabolic {SPDE}s with non-globally
              {L}ipschitz coefficients},
   JOURNAL = {Stochastic Process. Appl.},
  FJOURNAL = {Stochastic Processes and their Applications},
    VOLUME = {134},
      YEAR = {2021},
     PAGES = {55--93},
      ISSN = {0304-4149,1879-209X},
   MRCLASS = {60H15 (37L40 60H35)},
  MRNUMBER = {4200853},
MRREVIEWER = {David\ Cohen},
       DOI = {10.1016/j.spa.2020.12.003},
       URL = {https://doi.org/10.1016/j.spa.2020.12.003},
}

@article {MR2954615,
    AUTHOR = {de Pablo, Arturo and Quir\'os, Fernando and Rodr\'iguez, Ana
              and V\'azquez, Juan Luis},
     TITLE = {A general fractional porous medium equation},
   JOURNAL = {Comm. Pure Appl. Math.},
  FJOURNAL = {Communications on Pure and Applied Mathematics},
    VOLUME = {65},
      YEAR = {2012},
    NUMBER = {9},
     PAGES = {1242--1284},
      ISSN = {0010-3640,1097-0312},
   MRCLASS = {35R11 (35A01 35A02 35B65 35D35 35K57)},
  MRNUMBER = {2954615},
MRREVIEWER = {Erwin\ Topp},
       DOI = {10.1002/cpa.21408},
       URL = {https://doi.org/10.1002/cpa.21408},
}

@article {MR4754726,
    AUTHOR = {Ding, Xiao-Li and Wang, Dehua},
     TITLE = {Regularity analysis for {SEE}s with multiplicative f{B}ms and
              strong convergence for a fully discrete scheme},
   JOURNAL = {IMA J. Numer. Anal.},
  FJOURNAL = {IMA Journal of Numerical Analysis},
    VOLUME = {44},
      YEAR = {2024},
    NUMBER = {3},
     PAGES = {1435--1463},
      ISSN = {0272-4979,1464-3642},
   MRCLASS = {65C30 (35R60 60G22 60H15)},
  MRNUMBER = {4754726},
MRREVIEWER = {Xu\ Wang},
       DOI = {10.1093/imanum/drad019},
       URL = {https://doi.org/10.1093/imanum/drad019},
}

@article {MR4631988,
    AUTHOR = {Dozzi, Marco and Kolkovska, Ekaterina T. and L\'opez-Mimbela,
              Jos\'e{} A. and Touibi, Rim},
     TITLE = {Large time behaviour of semilinear stochastic partial
              differential equations perturbed by a mixture of {B}rownian
              and fractional {B}rownian motions},
   JOURNAL = {Stochastics},
  FJOURNAL = {Stochastics. An International Journal of Probability and
              Stochastic Processes},
    VOLUME = {95},
      YEAR = {2023},
    NUMBER = {7},
     PAGES = {1192--1217},
      ISSN = {1744-2508,1744-2516},
   MRCLASS = {60H15 (35B40 35B44 35K58 35R60 60G22)},
  MRNUMBER = {4631988},
MRREVIEWER = {Pavel\ K\v r\'i\v z},
       DOI = {10.1080/17442508.2023.2167518},
       URL = {https://doi.org/10.1080/17442508.2023.2167518},
}

@incollection {MR3236070,
    AUTHOR = {Dozzi, M. and Kolkovska, E. T. and L\'opez-Mimbela, J. A.},
     TITLE = {Finite-time blowup and existence of global positive solutions
              of a semi-linear stochastic partial differential equation with
              fractional noise},
 BOOKTITLE = {Modern stochastics and applications},
    SERIES = {Springer Optim. Appl.},
    VOLUME = {90},
     PAGES = {95--108},
 PUBLISHER = {Springer, Cham},
      YEAR = {2014},
      ISBN = {978-3-319-03511-6; 978-3-319-03512-3},
   MRCLASS = {60H15},
  MRNUMBER = {3236070},
MRREVIEWER = {Xiliang\ Fan},
       DOI = {10.1007/978-3-319-03512-3\_6},
       URL = {https://doi.org/10.1007/978-3-319-03512-3_6},
}

@article {MR2481295,
    AUTHOR = {Duncan, T. E. and Maslowski, B. and Pasik-Duncan, B.},
     TITLE = {Semilinear stochastic equations in a {H}ilbert space with a
              fractional {B}rownian motion},
   JOURNAL = {SIAM J. Math. Anal.},
  FJOURNAL = {SIAM Journal on Mathematical Analysis},
    VOLUME = {40},
      YEAR = {2009},
    NUMBER = {6},
     PAGES = {2286--2315},
      ISSN = {0036-1410,1095-7154},
   MRCLASS = {60H15 (60G18 60G22)},
  MRNUMBER = {2481295},
MRREVIEWER = {Hong\ Xue},
       DOI = {10.1137/08071764X},
       URL = {https://doi.org/10.1137/08071764X},
}

@article {MR1912142,
    AUTHOR = {Duncan, T. E. and Pasik-Duncan, B. and Maslowski, B.},
     TITLE = {Fractional {B}rownian motion and stochastic equations in
              {H}ilbert spaces},
   JOURNAL = {Stoch. Dyn.},
  FJOURNAL = {Stochastics and Dynamics},
    VOLUME = {2},
      YEAR = {2002},
    NUMBER = {2},
     PAGES = {225--250},
      ISSN = {0219-4937,1793-6799},
   MRCLASS = {60H15 (60G15 60H05)},
  MRNUMBER = {1912142},
MRREVIEWER = {Anna\ Karczewska},
       DOI = {10.1142/S0219493702000340},
       URL = {https://doi.org/10.1142/S0219493702000340},
}

@article {MR3915357,
    AUTHOR = {Dung, Nguyen Tien},
     TITLE = {The probability of finite-time blowup of a semi-linear {SPDE}
              with fractional noise},
   JOURNAL = {Statist. Probab. Lett.},
  FJOURNAL = {Statistics \& Probability Letters},
    VOLUME = {149},
      YEAR = {2019},
     PAGES = {86--92},
      ISSN = {0167-7152,1879-2103},
   MRCLASS = {60H15 (60H07)},
  MRNUMBER = {3915357},
MRREVIEWER = {Elisa\ Al\`os},
       DOI = {10.1016/j.spl.2019.01.030},
       URL = {https://doi.org/10.1016/j.spl.2019.01.030},
}

@article {MR3423246,
    AUTHOR = {Garrido-Atienza, Mar\'ia J. and Lu, Kening and Schmalfuss,
              Bj\"orn},
     TITLE = {Local pathwise solutions to stochastic evolution equations
              driven by fractional {B}rownian motions with {H}urst
              parameters {$H\in(1/3,1/2]$}},
   JOURNAL = {Discrete Contin. Dyn. Syst. Ser. B},
  FJOURNAL = {Discrete and Continuous Dynamical Systems. Series B. A Journal
              Bridging Mathematics and Sciences},
    VOLUME = {20},
      YEAR = {2015},
    NUMBER = {8},
     PAGES = {2553--2581},
      ISSN = {1531-3492,1553-524X},
   MRCLASS = {60H15 (34F05 60G22 60H05)},
  MRNUMBER = {3423246},
MRREVIEWER = {Xiliang\ Fan},
       DOI = {10.3934/dcdsb.2015.20.2553},
       URL = {https://doi.org/10.3934/dcdsb.2015.20.2553},
}

@article {MR3479690,
    AUTHOR = {Garrido-Atienza, Mar\'ia J. and Lu, Kening and Schmalfuss,
              Bj\"orn},
     TITLE = {Random dynamical systems for stochastic evolution equations
              driven by multiplicative fractional {B}rownian noise with
              {H}urst parameters {$H\in(1/3,1/2]$}},
   JOURNAL = {SIAM J. Appl. Dyn. Syst.},
  FJOURNAL = {SIAM Journal on Applied Dynamical Systems},
    VOLUME = {15},
      YEAR = {2016},
    NUMBER = {1},
     PAGES = {625--654},
      ISSN = {1536-0040},
   MRCLASS = {60H15 (26A33 26A42 60G22 60H05)},
  MRNUMBER = {3479690},
MRREVIEWER = {Stefano\ Bonaccorsi},
       DOI = {10.1137/15M1030303},
       URL = {https://doi.org/10.1137/15M1030303},
}

@book {MR610244,
    AUTHOR = {Henry, Daniel},
     TITLE = {Geometric theory of semilinear parabolic equations},
    SERIES = {Lecture Notes in Mathematics},
    VOLUME = {840},
 PUBLISHER = {Springer-Verlag, Berlin-New York},
      YEAR = {1981},
     PAGES = {iv+348},
      ISBN = {3-540-10557-3},
   MRCLASS = {35K55 (34G20 58D25)},
  MRNUMBER = {610244},
MRREVIEWER = {J.\ A.\ Goldstein},
}

@article {MR3042495,
    AUTHOR = {H\"ofling, Felix and Franosch, Thomas},
     TITLE = {Anomalous transport in the crowded world of biological cells},
   JOURNAL = {Rep. Progr. Phys.},
  FJOURNAL = {Reports on Progress in Physics},
    VOLUME = {76},
      YEAR = {2013},
    NUMBER = {4},
     PAGES = {046602, 50},
      ISSN = {0034-4885,1361-6633},
   MRCLASS = {92C37},
  MRNUMBER = {3042495},
       DOI = {10.1088/0034-4885/76/4/046602},
       URL = {https://doi.org/10.1088/0034-4885/76/4/046602},
}

@article {MR2130224,
    AUTHOR = {Hu, Yaozhong},
     TITLE = {Integral transformations and anticipative calculus for
              fractional {B}rownian motions},
   JOURNAL = {Mem. Amer. Math. Soc.},
  FJOURNAL = {Memoirs of the American Mathematical Society},
    VOLUME = {175},
      YEAR = {2005},
    NUMBER = {825},
     PAGES = {viii+127},
      ISSN = {0065-9266,1947-6221},
   MRCLASS = {60G15 (26A33 44A15)},
  MRNUMBER = {2130224},
MRREVIEWER = {H.\ Vishnu\ Hebbar},
       DOI = {10.1090/memo/0825},
       URL = {https://doi.org/10.1090/memo/0825},
}

@article {MR3372078,
    AUTHOR = {Kov\'acs, Mih\'aly and Larsson, Stig and Lindgren, Fredrik},
     TITLE = {On the backward {E}uler approximation of the stochastic
              {A}llen-{C}ahn equation},
   JOURNAL = {J. Appl. Probab.},
  FJOURNAL = {Journal of Applied Probability},
    VOLUME = {52},
      YEAR = {2015},
    NUMBER = {2},
     PAGES = {323--338},
      ISSN = {0021-9002,1475-6072},
   MRCLASS = {65M75 (35R60 60H15 60H35)},
  MRNUMBER = {3372078},
       DOI = {10.1239/jap/1437658601},
       URL = {https://doi.org/10.1239/jap/1437658601},
}

@article {MR3795566,
    AUTHOR = {Kov\'acs, Mih\'aly and Larsson, Stig and Lindgren, Fredrik},
     TITLE = {On the discretisation in time of the stochastic {A}llen-{C}ahn
              equation},
   JOURNAL = {Math. Nachr.},
  FJOURNAL = {Mathematische Nachrichten},
    VOLUME = {291},
      YEAR = {2018},
    NUMBER = {5-6},
     PAGES = {966--995},
      ISSN = {0025-584X,1522-2616},
   MRCLASS = {60H15 (60H35 65M75)},
  MRNUMBER = {3795566},
       DOI = {10.1002/mana.201600283},
       URL = {https://doi.org/10.1002/mana.201600283},
}

@book {MR3154916,
    AUTHOR = {Kruse, Raphael},
     TITLE = {Strong and weak approximation of semilinear stochastic
              evolution equations},
    SERIES = {Lecture Notes in Mathematics},
    VOLUME = {2093},
 PUBLISHER = {Springer, Cham},
      YEAR = {2014},
     PAGES = {xiv+177},
      ISBN = {978-3-319-02230-7; 978-3-319-02231-4},
   MRCLASS = {60H15 (35R60 60H07 65-02 65Cxx)},
  MRNUMBER = {3154916},
MRREVIEWER = {Roger\ Pettersson},
       DOI = {10.1007/978-3-319-02231-4},
       URL = {https://doi.org/10.1007/978-3-319-02231-4},
}

@article {MR4665496,
    AUTHOR = {Lin, Xiaofang and Neam\c tu, Alexandra and Zeng, Caibin},
     TITLE = {Existence of smooth stable manifolds for a class of parabolic
              {SPDE}s with fractional noise},
   JOURNAL = {J. Funct. Anal.},
  FJOURNAL = {Journal of Functional Analysis},
    VOLUME = {286},
      YEAR = {2024},
    NUMBER = {2},
     PAGES = {Paper No. 110227, 71},
      ISSN = {0022-1236,1096-0783},
   MRCLASS = {60H15 (37H05 37L55 60G22)},
  MRNUMBER = {4665496},
MRREVIEWER = {Jan\ I.\ Seidler},
       DOI = {10.1016/j.jfa.2023.110227},
       URL = {https://doi.org/10.1016/j.jfa.2023.110227},
}

@article {MR4844817,
    AUTHOR = {L\'opez-Mimbela, Jos\'e{} Alfredo and P\'erez-Su\'arez,
              Gerardo},
     TITLE = {Blowup probability of positive solutions of a semilinear
              {SPDE} driven by a rough {G}aussian noise},
   JOURNAL = {J. Math. Anal. Appl.},
  FJOURNAL = {Journal of Mathematical Analysis and Applications},
    VOLUME = {546},
      YEAR = {2025},
    NUMBER = {1},
     PAGES = {Paper No. 129175, 54},
      ISSN = {0022-247X,1096-0813},
   MRCLASS = {60H15},
  MRNUMBER = {4844817},
MRREVIEWER = {Mounir\ Zili},
       DOI = {10.1016/j.jmaa.2024.129175},
       URL = {https://doi.org/10.1016/j.jmaa.2024.129175},
}

@article {MR2399277,
    AUTHOR = {Maas, Jan and van Neerven, Jan},
     TITLE = {A {C}lark-{O}cone formula in {UMD} {B}anach spaces},
   JOURNAL = {Electron. Commun. Probab.},
  FJOURNAL = {Electronic Communications in Probability},
    VOLUME = {13},
      YEAR = {2008},
     PAGES = {151--164},
      ISSN = {1083-589X},
   MRCLASS = {60H07 (46N30 60H05)},
  MRNUMBER = {2399277},
MRREVIEWER = {Jorge\ A.\ Le\'on},
       DOI = {10.1214/ECP.v13-1361},
       URL = {https://doi.org/10.1214/ECP.v13-1361},
}

@article {MR242239,
    AUTHOR = {Mandelbrot, Benoit B. and Van Ness, John W.},
     TITLE = {Fractional {B}rownian motions, fractional noises and
              applications},
   JOURNAL = {SIAM Rev.},
  FJOURNAL = {SIAM Review. A Publication of the Society for Industrial and
              Applied Mathematics},
    VOLUME = {10},
      YEAR = {1968},
     PAGES = {422--437},
      ISSN = {1095-7200},
   MRCLASS = {60.40},
  MRNUMBER = {242239},
MRREVIEWER = {D.\ R.\ Brillinger},
       DOI = {10.1137/1010093},
       URL = {https://doi.org/10.1137/1010093},
}

@article {MR1994773,
    AUTHOR = {Maslowski, Bohdan and Nualart, David},
     TITLE = {Evolution equations driven by a fractional {B}rownian motion},
   JOURNAL = {J. Funct. Anal.},
  FJOURNAL = {Journal of Functional Analysis},
    VOLUME = {202},
      YEAR = {2003},
    NUMBER = {1},
     PAGES = {277--305},
      ISSN = {0022-1236,1096-0783},
   MRCLASS = {60H10 (34F05 35R60 37L55 60H15)},
  MRNUMBER = {1994773},
MRREVIEWER = {M.\ Z\"ahle},
       DOI = {10.1016/S0022-1236(02)00065-4},
       URL = {https://doi.org/10.1016/S0022-1236(02)00065-4},
}

@article {MR1822771,
    AUTHOR = {M\'emin, Jean and Mishura, Yulia and Valkeila, Esko},
     TITLE = {Inequalities for the moments of {W}iener integrals with
              respect to a fractional {B}rownian motion},
   JOURNAL = {Statist. Probab. Lett.},
  FJOURNAL = {Statistics \& Probability Letters},
    VOLUME = {51},
      YEAR = {2001},
    NUMBER = {2},
     PAGES = {197--206},
      ISSN = {0167-7152,1879-2103},
   MRCLASS = {60H05 (60G15)},
  MRNUMBER = {1822771},
MRREVIEWER = {Laurent\ Decreusefond},
       DOI = {10.1016/S0167-7152(00)00157-7},
       URL = {https://doi.org/10.1016/S0167-7152(00)00157-7},
}

@article{METZLER20001,
title = {The random walk's guide to anomalous diffusion: a fractional dynamics approach},
journal = {Physics Reports},
volume = {339},
number = {1},
pages = {1-77},
year = {2000},
issn = {0370-1573},
doi = {https://doi.org/10.1016/S0370-1573(00)00070-3},
url = {https://www.sciencedirect.com/science/article/pii/S0370157300000703},
author = {Ralf Metzler and Joseph Klafter}
}

@book {MR2378138,
    AUTHOR = {Mishura, Yuliya S.},
     TITLE = {Stochastic calculus for fractional {B}rownian motion and
              related processes},
    SERIES = {Lecture Notes in Mathematics},
    VOLUME = {1929},
 PUBLISHER = {Springer-Verlag, Berlin},
      YEAR = {2008},
     PAGES = {xviii+393},
      ISBN = {978-3-540-75872-3},
   MRCLASS = {60G15 (60-02 60H05 60H10 62M09 62M20 62P05 91B28)},
  MRNUMBER = {2378138},
MRREVIEWER = {Ivan\ Nourdin},
       DOI = {10.1007/978-3-540-75873-0},
       URL = {https://doi.org/10.1007/978-3-540-75873-0},
}

@article{naik2026existence,
  title={Existence, {U}niqueness, and {P}athwise {R}egularity for {M}ultidimensional {S}emilinear {SPDE}s with {L}ocally {L}ipschitz {C}oefficients and {R}ough {I}nitial {D}ata},
  author={Naik, Jitendra Nath and Tripathi, Lok Pati},
  journal={arXiv preprint arXiv:2607.13341},
  year={2026}
}

@book {MR2200233,
    AUTHOR = {Nualart, David},
     TITLE = {The {M}alliavin calculus and related topics},
    SERIES = {Probability and its Applications (New York)},
   EDITION = {Second},
 PUBLISHER = {Springer-Verlag, Berlin},
      YEAR = {2006},
     PAGES = {xiv+382},
      ISBN = {978-3-540-28328-7; 3-540-28328-5},
   MRCLASS = {60-02 (60H07 60H30)},
  MRNUMBER = {2200233},
MRREVIEWER = {Daniel\ Ocone},
}

@book {MR710486,
    AUTHOR = {Pazy, A.},
     TITLE = {Semigroups of linear operators and applications to partial
              differential equations},
    SERIES = {Applied Mathematical Sciences},
    VOLUME = {44},
 PUBLISHER = {Springer-Verlag, New York},
      YEAR = {1983},
     PAGES = {viii+279},
      ISBN = {0-387-90845-5},
   MRCLASS = {47D05 (34Gxx 35Fxx 35Gxx 47H20)},
  MRNUMBER = {710486},
MRREVIEWER = {H.\ O.\ Fattorini},
       DOI = {10.1007/978-1-4612-5561-1},
       URL = {https://doi.org/10.1007/978-1-4612-5561-1},
}

@article {MR3201985,
    AUTHOR = {Pronk, Matthijs and Veraar, Mark},
     TITLE = {Tools for {M}alliavin calculus in {UMD} {B}anach spaces},
   JOURNAL = {Potential Anal.},
  FJOURNAL = {Potential Analysis. An International Journal Devoted to the
              Interactions between Potential Theory, Probability Theory,
              Geometry and Functional Analysis},
    VOLUME = {40},
      YEAR = {2014},
    NUMBER = {4},
     PAGES = {307--344},
      ISSN = {0926-2601,1572-929X},
   MRCLASS = {60H07 (60B11 60H05)},
  MRNUMBER = {3201985},
MRREVIEWER = {H\'el\`ene\ Airault},
       DOI = {10.1007/s11118-013-9350-0},
       URL = {https://doi.org/10.1007/s11118-013-9350-0},
}

@article {MR3977202,
    AUTHOR = {Qi, Ruisheng and Wang, Xiaojie},
     TITLE = {Optimal error estimates of {G}alerkin finite element methods
              for stochastic {A}llen-{C}ahn equation with additive noise},
   JOURNAL = {J. Sci. Comput.},
  FJOURNAL = {Journal of Scientific Computing},
    VOLUME = {80},
      YEAR = {2019},
    NUMBER = {2},
     PAGES = {1171--1194},
      ISSN = {0885-7474,1573-7691},
   MRCLASS = {60H35 (60H15 65M60 65M75)},
  MRNUMBER = {3977202},
       DOI = {10.1007/s10915-019-00973-8},
       URL = {https://doi.org/10.1007/s10915-019-00973-8},
}

@article{sankar2022blow,
  title={Blow-up estimates for a system of semilinear {SPDE}s driven by mixed fractional {B}rownian motions},
  author={Sankar, S and Mohan, Manil T and Karthikeyan, S},
  journal={arXiv preprint arXiv:2207.12343},
  year={2022}
}

@article {MR2013981,
    AUTHOR = {Tindel, S. and Tudor, C. A. and Viens, F.},
     TITLE = {Stochastic evolution equations with fractional {B}rownian
              motion},
   JOURNAL = {Probab. Theory Related Fields},
  FJOURNAL = {Probability Theory and Related Fields},
    VOLUME = {127},
      YEAR = {2003},
    NUMBER = {2},
     PAGES = {186--204},
      ISSN = {0178-8051,1432-2064},
   MRCLASS = {60H15 (60G15)},
  MRNUMBER = {2013981},
MRREVIEWER = {Ali\ S\"uleyman\ \"Ust\"unel},
       DOI = {10.1007/s00440-003-0282-2},
       URL = {https://doi.org/10.1007/s00440-003-0282-2},
}

@article {MR4140034,
    AUTHOR = {Wang, Xiaojie},
     TITLE = {An efficient explicit full-discrete scheme for strong
              approximation of stochastic {A}llen-{C}ahn equation},
   JOURNAL = {Stochastic Process. Appl.},
  FJOURNAL = {Stochastic Processes and their Applications},
    VOLUME = {130},
      YEAR = {2020},
    NUMBER = {10},
     PAGES = {6271--6299},
      ISSN = {0304-4149,1879-209X},
   MRCLASS = {65M70 (60H15 60H35 65M15 65M75)},
  MRNUMBER = {4140034},
MRREVIEWER = {Ali\ M. S. Sayfy},
       DOI = {10.1016/j.spa.2020.05.011},
       URL = {https://doi.org/10.1016/j.spa.2020.05.011},
}

@article{zhang2026optimal,
  title={Optimal order error estimates of a full discretization to stochastic {A}llen-{C}ahn equation driven by fractional noise},
  author={Zhang, Minxing and Zou, Yongkui and Chai, Shimin and Guan, Qingguang},
  journal={arXiv preprint arXiv:2612.01346},
  year={2026}
}

@article {MR5047196,
    AUTHOR = {Zhang, Minxing and Zou, Yongkui and Zhang, Ran and Cao,
              Yanzhao},
     TITLE = {Weak convergence of drift-implicit {E}uler and spectral
              {G}alerkin approximation to stochastic {A}llen-{C}ahn equation
              driven by multiplicative trace-class noise},
   JOURNAL = {J. Sci. Comput.},
  FJOURNAL = {Journal of Scientific Computing},
    VOLUME = {107},
      YEAR = {2026},
    NUMBER = {1},
     PAGES = {Paper No. 33, 47},
      ISSN = {0885-7474,1573-7691},
   MRCLASS = {65C30 (60H15 60H35)},
  MRNUMBER = {5047196},
       DOI = {10.1007/s10915-026-03240-9},
       URL = {https://doi.org/10.1007/s10915-026-03240-9},
}

@article {MR3459731,
    AUTHOR = {Zhang, Yinghan and Yang, Xiaoyuan},
     TITLE = {Stochastic elastic equation driven by fractional {B}rownian
              motion},
   JOURNAL = {Stochastics},
  FJOURNAL = {Stochastics. An International Journal of Probability and
              Stochastic Processes},
    VOLUME = {88},
      YEAR = {2016},
    NUMBER = {3},
     PAGES = {415--427},
      ISSN = {1744-2508,1744-2516},
   MRCLASS = {60H15 (35R60 65M06)},
  MRNUMBER = {3459731},
MRREVIEWER = {Mar\'ia\ J.\ Garrido-Atienza},
       DOI = {10.1080/17442508.2015.1079636},
       URL = {https://doi.org/10.1080/17442508.2015.1079636},
}

@article {MR4704869,
    AUTHOR = {Amali Paul Rose, Gregory and Suvinthra, Murugan and
              Balachandran, Krishnan},
     TITLE = {Large deviation principle for the stochastic
              {C}ahn-{H}illiard/{A}llen-{C}ahn equation with fractional
              noise},
   JOURNAL = {Stoch. Anal. Appl.},
  FJOURNAL = {Stochastic Analysis and Applications},
    VOLUME = {42},
      YEAR = {2024},
    NUMBER = {2},
     PAGES = {327--353},
      ISSN = {0736-2994,1532-9356},
   MRCLASS = {60H15 (60F10 60G22)},
  MRNUMBER = {4704869},
       DOI = {10.1080/07362994.2023.2254371},
       URL = {https://doi.org/10.1080/07362994.2023.2254371},
}

@article {MeierCritical1990,
    AUTHOR = {Meier, Peter},
     TITLE = {On the critical exponent for reaction-diffusion equations},
   JOURNAL = {Arch. Rational Mech. Anal.},
    VOLUME = {109},
      YEAR = {1990},
     PAGES = {63--71},
       DOI = {10.1007/BF00377979},
}

@article {QiCritical1998,
    AUTHOR = {Qi, Yuan-Wei},
     TITLE = {The critical exponents of parabolic equations and blow-up in {$\mathbf{R}^n$}},
   JOURNAL = {Proc. Roy. Soc. Edinburgh Sect. A},
    VOLUME = {128},
      YEAR = {1998},
    NUMBER = {1},
     PAGES = {123--136},
       DOI = {10.1017/S0308210500027190},
}

@article {MR4001062,
    AUTHOR = {Hesse, Robert and Neam\c tu, Alexandra},
     TITLE = {Local mild solutions for rough stochastic partial differential
              equations},
   JOURNAL = {J. Differential Equations},
  FJOURNAL = {Journal of Differential Equations},
    VOLUME = {267},
      YEAR = {2019},
    NUMBER = {11},
     PAGES = {6480--6538},
      ISSN = {0022-0396,1090-2732},
   MRCLASS = {60H15 (60G22 60H05 60L20)},
  MRNUMBER = {4001062},
MRREVIEWER = {Le\ Chen},
       DOI = {10.1016/j.jde.2019.06.026},
       URL = {https://doi.org/10.1016/j.jde.2019.06.026},
}

@article {MR5131079,
    AUTHOR = {Sankar, S. and Mohan, Manil T. and Karthikeyan, S.},
     TITLE = {Global existence and non-existence of weak solutions for
              non-local stochastic semilinear reaction-diffusion equations
              driven by a fractional noise},
   JOURNAL = {Infin. Dimens. Anal. Quantum Probab. Relat. Top.},
  FJOURNAL = {Infinite Dimensional Analysis, Quantum Probability and Related
              Topics},
    VOLUME = {29},
      YEAR = {2026},
    NUMBER = {3},
     PAGES = {Paper No. 2650009, 39},
      ISSN = {0219-0257,1793-6306},
   MRCLASS = {35R60 (35B44 35B50 60H15)},
  MRNUMBER = {5131079},
       DOI = {10.1142/S0219025726500098},
       URL = {https://doi.org/10.1142/S0219025726500098},
}

@article {BlomkerNeamtu2022,
    AUTHOR = {Bl\"omker, Dirk and Neam\c tu, Alexandra},
     TITLE = {Amplitude equations for {SPDE}s driven by fractional additive
              noise with small {H}urst parameter},
   JOURNAL = {Stoch. Dyn.},
    VOLUME = {22},
      YEAR = {2022},
    NUMBER = {3},
     PAGES = {Paper No. 2240013},
       DOI = {10.1142/S0219493722400135},
}

@article {DingBrehierWang2026,
    AUTHOR = {Ding, Xiao-Li and Br\'ehier, Charles-Edouard and Wang, Dehua},
     TITLE = {Analysis of splitting schemes for stochastic evolution equations
              with non-{L}ipschitz nonlinearities driven by fractional noise},
   JOURNAL = {Discrete Contin. Dyn. Syst.},
      YEAR = {2026},
       DOI = {10.3934/dcds.2026132},
      NOTE = {arXiv:2512.09733},
}
\end{document}